\documentclass[11pt]{amsart}

\usepackage[T1]{fontenc}
\usepackage{amsmath,amssymb,amsfonts,mathtools,mathrsfs}
\usepackage[a4paper,margin=27mm]{geometry}
\usepackage{mathpazo}
\usepackage{microtype}
\usepackage{booktabs,array,needspace}
\usepackage{tikz}
\usetikzlibrary{arrows.meta,calc,decorations.markings}
\usepackage[hidelinks,unicode]{hyperref}
\hypersetup{
  pdftitle={A cohomological metric on spin moduli space},
  pdfsubject={Character varieties, the spin cohomology metric, and graph coordinates},
  pdfkeywords={spin moduli, character varieties, Eichler-Shimura, cohomological metric}}
\allowdisplaybreaks[2]
\numberwithin{equation}{section}

\theoremstyle{plain}
\newtheorem{thm}{Theorem}
\newtheorem{theorem}{Theorem}[section]
\newtheorem{proposition}[theorem]{Proposition}
\newtheorem{lemma}[theorem]{Lemma}
\newtheorem{corollary}[theorem]{Corollary}
\theoremstyle{definition}
\newtheorem{definition}[theorem]{Definition}
\newtheorem{example}[theorem]{Example}
\newtheorem{problem}[theorem]{Problem}
\theoremstyle{remark}
\newtheorem{remark}[theorem]{Remark}

\newcommand{\R}{\mathbb R}

\newcommand{\C}{\mathbb C}
\newcommand{\Z}{\mathbb Z}
\newcommand{\HH}{\mathbb H}
\newcommand{\V}{\mathbb V}

\newcommand{\M}{\mathcal M}
\newcommand{\cP}{\mathcal P}
\newcommand{\cl}{\mathcal L}
\newcommand{\cc}{\mathcal C}
\newcommand{\cF}{\mathcal F}
\newcommand{\Hrel}{H^1(S,\partial S;\V_\rho)}
\newcommand{\Habs}{H^1(S;\V_\rho)}

\newcommand{\NS}{\mathrm{NS}}

\newcommand{\dd}{\mathrm d}
\newcommand{\PD}{\mathrm{PD}}
\DeclareMathOperator{\tr}{tr}
\DeclareMathOperator{\im}{im}
\DeclareMathOperator{\coker}{coker}

\DeclareMathOperator{\Pf}{Pf}
\DeclareMathOperator{\Sym}{Sym}
\DeclareMathOperator{\SL}{SL}

\DeclareMathOperator{\Hom}{Hom}

\DeclareMathOperator{\Mod}{Mod}

\newcommand{\cR}{\mathcal R}

\newcommand{\cC}{\mathcal C}

\DeclareMathOperator{\PSL}{PSL}

\DeclareMathOperator{\Ber}{Ber}
\DeclareMathOperator{\OSp}{OSp}

\title{A cohomological metric on spin moduli space}
\author{Nariya Kawazumi}
\address{Graduate School of Mathematical Sciences, University of Tokyo, Tokyo 153-8914, Japan}
\email{\href{mailto:kawazuminariya@g.ecc.u-tokyo.ac.jp}{kawazuminariya at g.ecc.u-tokyo.ac.jp}}
\author{Paul Norbury}
\address{School of Mathematics and Statistics, University of Melbourne, VIC 3010, Australia}
\email{\href{mailto:norbury@unimelb.edu.au}{norbury at unimelb.edu.au}}
\thanks{}
\date{\today}

\begin{document}

\begin{abstract}
We study a symmetric pairing on the cohomology bundle associated with
the standard rank-two local system over the
$\SL(2,\mathbb R)$ character variety of a surface which restricts to a metric on the Fuchsian locus.
On the cuspidal Fuchsian locus, the spin Eichler--Shimura isomorphism identifies
this metric with the positive Petersson pairing on meromorphic
$(3/2)$-differentials. We give local formulas for the metric using a fatgraph model for twisted homology and describe their transformations under Whitehead moves using dimers.
\end{abstract}
\maketitle
\tableofcontents

\section{Introduction}\label{sec:introduction}

The purpose of this paper is to construct a metric on a natural cohomology
bundle defined over the moduli space of spin hyperbolic surfaces, in particular in order to allow surfaces
with positive-length geodesic boundary. 

Let $\M_{g}$ denote the moduli space of  smooth, genus $g\geq 2$ curves $C$. Define the Weil--Petersson pairing on the cotangent space $T^*_{C}\M_{g}\cong H^0(C,K_C^{\otimes2})$ by
\begin{equation*}  
 \langle\eta_1,\eta_2\rangle
 :=\int_C\frac{\overline{\eta_1}\eta_2}{h},\qquad \eta_1,\eta_2\in H^0(C,K_C^{\otimes2}),
\end{equation*}
where $h$ is the hyperbolic metric in the conformal class of $C$.
By duality this defines a Hermitian metric on $\M_{g}$.  This metric is K\"ahler:
\[
h
_{\mathrm{WP}}=g_{\mathrm{WP}}+i\omega
_{\mathrm{WP}},
\]
where $g_{\mathrm{WP}}$ is the Weil--Petersson Riemannian metric
and $\omega
_{\mathrm{WP}}$ is its K\"ahler form. They satisfy
$\omega
_{\mathrm{WP}}(u,v)=g_{\mathrm{WP}}(Ju,v)$,
where $J$ is the complex structure on $\M
_g$.

An analogous spin pairing is motivated by super Riemann
surfaces, which may be viewed, roughly, as thickenings of
Riemann surfaces by odd nilpotent directions. Their reduced
curves carry induced spin structures: line bundles $L$
equipped with an isomorphism $L^{\otimes 2}\cong K_C$.
This allows one to define $(3/2)$-differentials as sections
of $K_C^{3/2}:=K_C\otimes L$.

In the deformation theory of super Riemann surfaces,
$(3/2)$-differentials describe the odd cotangent directions,
just as quadratic differentials describe the cotangent
directions \cite[Section~2.2]{WitNot} to the moduli space of Riemann surfaces.  The corresponding part of the super Weil--Petersson metric
motivates the following Hermitian pairing, whose definition
uses only ordinary spin geometry.
Define a Hermitian metric on $H^0(C,K_C^{3/2})$ by
\begin{equation}  \label{hermetric} 
\langle\eta_1,\eta_2\rangle:=\int_C\frac{\overline{\eta_1}\eta_2}{\sqrt{h}},\qquad \eta_1,\eta_2\in H^0(C,K_C^{3/2})
\end{equation}
where $\sqrt h$ denotes the induced Hermitian metric on $L^{-1}=T_C^{1/2}$, and locally is given by the square root of the hyperbolic metric.

Goldman identified the Weil--Petersson symplectic form $\omega_{\mathrm{WP}}$ with
a cohomological pairing on the Fuchsian locus of the
$\PSL(2,\mathbb R)$ character variety \cite{GolSym}.
Together with the complex structure of Teichm\"uller space,
this recovers the Weil--Petersson metric.

 The main outcome of this paper is an intrinsic character-variety construction of the spin pairing. For closed surfaces, by an argument analogous to Goldman's proof in \cite{GolSym}, the spin Eichler--Shimura correspondence identifies the resulting real symmetric pairing with the real part of \eqref{hermetric}, and hence proves its positivity.  More generally, on the cuspidal Fuchsian locus for punctured surfaces, it recovers the real part of  the meromorphic generalisation of the pairing---see \eqref{hermetricm}. A doubling argument generalises positivity of the pairing over surfaces with positive geodesic boundary lengths.

Define the $\SL(2,\mathbb R)$ character variety of a finite type oriented surface $S$ with boundary by
\[
\mathcal X(S)
=
\Hom\bigl(\pi_1(S),\SL(2,\mathbb R)\bigr)/\SL(2,\mathbb R),
\]
where $\SL(2,\mathbb R)$ acts on representations by conjugation.    
The Fuchsian locus $\cF\subset\mathcal X(S)$ consists of  representations
$
\rho:\pi_1(S)\to \SL(2,\R)
$ 
whose composition $\pi\circ\rho$, with the natural homomorphism $\pi:\SL(2,\R)\to \PSL(2,\R)$, is Fuchsian.

The boundary \(\partial S\) consists of the compact boundary components together with a boundary circle around each puncture. The spin structure defined by \(\rho\) has \emph{Neveu--Schwarz}, respectively \emph{Ramond}, behaviour at a boundary component $\beta_i$ when the trace of its peripheral holonomy is negative, respectively positive. Encode the prescribed boundary types by
\[
\sigma=(\sigma_1,\ldots,\sigma_n)\in\{0,1\}^n,
\qquad
\operatorname{sgn}\tr\rho(\beta_i)=(-1)^{\sigma_i},
\]
so that \(\sigma_i=1\) is Neveu--Schwarz and \(\sigma_i=0\) is Ramond.
Fix the conjugacy class of \(\rho(\beta_i)\) to have eigenvalues $(-1)^{\sigma_i}e^{\pm L_i/2}$,
and when \(L_i=0\), fix the corresponding parabolic conjugacy class.  
Denote the intersection of \(\cF\) with this relative character variety by
\[
\cF_{g,\sigma}(L_1,\ldots,L_n)\subset\mathcal X(S).
\]
Each connected component of $\cF_{g,\sigma}(\mathbf L)$ is naturally identified with the Teichmüller space of marked hyperbolic surfaces with boundary lengths $\mathbf L=(L_1,\ldots,L_n)$ and a fixed spin structure of boundary type $\sigma$.
The convex core of $\HH^2/(\pi\circ\rho)(\pi_1(S))$, for
\(\rho\in\cF_{g,\sigma}(\mathbf L)\), 
gives \(S\) a hyperbolic metric with geodesic boundary components of lengths \(L_i\) when \(L_i>0\) and cusps when \(L_i=0\), while the lift \(\rho\) determines the spin structure.

For \(\rho\in\cF_{g,\sigma}(\mathbf L)\), denote by $\V_\rho\to S$
the rank two local system, or equivalently flat real vector bundle, associated to the standard representation of \(\SL(2,\R)\), and by
\[
\omega:\V_\rho\otimes\V_\rho\to\R
\]
its invariant symplectic form.  On homology with local coefficients $H_1(S; \V_\rho)$, define the twisted intersection pairing by combining the intersection
pairing on $S$ with $\omega$,
\begin{equation}   \label{Qpair}
I_\rho:H_1(S; \V_\rho)\otimes H_1(S; \V_\rho)\to\R.
\end{equation}
Since both the intersection pairing and $\omega$ are skew-symmetric, $I_\rho$ is symmetric.
Let
\[
 V_\partial=
 \im\left\{
 H_1(\partial S; \V_\rho)
 \to H_1(S; \V_\rho)
 \right\}.
\]
Then $\ker I_\rho=V_\partial\cong\R^{R_0}$, where $R_0\subset R$ is the set of Ramond cusps, and $I_\rho$ induces a nondegenerate symmetric form
\begin{equation}\label{eq:ramond-quotient}
Q_\rho:
 \bigl(H_1(S; \V_\rho)/V_\partial\bigr)^{\otimes2}
 \to\R.
\end{equation}
The quotient vector spaces  $H_1(S;\V_\rho)/V_\partial$, over $[\rho]\in\cF_{g,\sigma}(\mathbf L)\subset\mathcal X(S)$,
define a natural real vector bundle $\widehat{E}_{g,\sigma}(\mathbf L)\to\cF_{g,\sigma}(\mathbf L)$
equipped with a symmetric bilinear form defined by $Q_\rho$.

The mapping class group acts on $\mathcal F_{g,\sigma}(\mathbf L)$ by
change of marking and permutes its connected components.  For $2g-2+n>0$, $n\geq0$, $\sigma\in\{0,1\}^n$ and $\mathbf L=(L_1,\ldots,L_n)\in\R_{\geq0}^n$ we define
\[
\mathcal M^{\mathrm{spin}}_{g,\sigma}(\mathbf L)
=
\mathcal F_{g,\sigma}(\mathbf L)/\Mod(S).
\]
The bundle $\widehat{E}_{g,\sigma}(\mathbf L)$ descends to a bundle $E_{g,\sigma}(\mathbf L)\to\mathcal M^{\mathrm{spin}}_{g,\sigma}(\mathbf L)$.

In the following we use the term \emph{cuspidal locus} for the locus on which every boundary component is a cusp, allowing the boundary to be empty.

\begin{thm}\label{thm:main}
The pairing \eqref{eq:ramond-quotient} defines a positive-definite symmetric form $Q$ on the real vector bundle $\widehat{E}_{g,\sigma}(\mathbf L)$.
The construction is natural under the action of $\Mod(S)$ and therefore defines a metric
on \[
 E_{g,\sigma}(\mathbf L)
 \to
 \M^{\mathrm{spin}}_{g,\sigma}(\mathbf L)
\]
which recovers the real part of the Hermitian metric \eqref{hermetricm} on the cuspidal locus.
\end{thm}
When $S$ is closed, Theorem~\ref{thm:main} shows that the pairing \eqref{Qpair} recovers the real part of the Hermitian metric \eqref{hermetric}.  

One motivation for this work comes from super Weil--Petersson volumes.
Stanford and Witten \cite{SWiJTG} construct the super-volume
measure over the moduli space of super Riemann surfaces from the torsion of flat $\OSp(1|2)$ connections.  The odd part of
$\mathfrak{osp}(1|2)$ carries the standard $\SL(2,\R)$ representation
used here. 
An alternative construction \cite{NorSup} realises these super volumes up to normalisation as
integrals over the moduli space of spin curves of
\[
 e(E,\nabla)\exp(\omega_{\mathrm{WP}}),
 \qquad
 e(E,\nabla)=\Pf\!\left(\frac{\Omega_\nabla}{2\pi}\right),
\]
where $\Omega_\nabla$ is the curvature of a natural metric
connection $\nabla$ on $E=E_{g,\sigma}(\mathbf L)$. The natural connection $\nabla$ compatible with the metric in Theorem~\ref{thm:main} is given by the Chern connection over the cuspidal locus, and more generally for positive geodesic boundary lengths it is an orthogonal projection of the Chern connection obtained via the doubled surface---see
Proposition~\ref{prop:projected-connection}.

A further aim of this work is to express the metric on $E_{g,\sigma}(\mathbf L)$ in local coordinates.
For $n>0$, choose a trivalent fatgraph
spine $\Gamma\subset S$ and represent the flat bundle by parallel transport 
edge maps. Here a fatgraph, or ribbon graph, is a graph with a cyclic order of
the half-edges at each vertex. The twisted cycle space
\[
 W_\Gamma=\ker\{\partial_\rho:C_1(\Gamma;\V_\rho)
                    \to C_0(\Gamma;\V_\rho)\}
 \cong H_1(S;\V_\rho)
\]
provides a finite-dimensional model of the construction.   Let
$V_\partial^\Gamma\subset W_\Gamma$ be the image of the Ramond cusp boundary
cycles, and put 
\[\overline W_\Gamma=W_\Gamma/V_\partial^\Gamma.
\]
A dimer $D$ is called \emph{admissible} if each Ramond cusp boundary component contains at least one dimer edge.  This guarantees that the holonomy
around every circle of $\Gamma\setminus D$ has no eigenvalue $1$.

At each vertex $v$, let $a_{v,1},a_{v,2},a_{v,3}$ be the
signed half-edge values of $\xi\in W_\Gamma$, in the cyclic order
induced by the surface orientation.  The metric admits the following explicit description in fatgraph coordinates.
\begin{thm}\label{thm:graph-main}
When $n>0$, let $\Gamma$ be a trivalent fatgraph spine of $S$ with graph connection induced by $\rho$.
\begin{enumerate}
\item  The metric on $\overline W_\Gamma$ is induced by the quadratic form 
\[Q_\rho([\xi],[\xi])
 =\sum_{v\in V(\Gamma)}\omega(a_{v,1},a_{v,2}).\]
\item For an admissible dimer \(D\), the metric \(Q_\rho\) has an explicit matrix $\overline G$ under the identification
\[
\overline W_\Gamma\cong (\R^2)^D/\R^{R_0}.
\]
\item Whitehead moves and changes of dimer induce isometries, with transition matrices satisfying
\[
 \overline F^{\,t}\overline G'\overline F=\overline G.
\]
\end{enumerate}
\end{thm}

Section~\ref{sec:topology} constructs the pairing over the character variety, identifies its
kernel and proves naturality. Section~\ref{sec:shimura} gives a
 spin Eichler--Shimura proof of positivity of the pairing over the cuspidal locus. Theorem~\ref{thm:main}
then follows by a doubling argument.  Section~\ref{sec:graph} proves
Theorem~\ref{thm:graph-main} deriving the local vertex formula, then
the dimer matrices and their full Whitehead transitions.
Section~\ref{sec:super} discusses the relation of the metric to
super volumes and open questions.
The appendices contain local matrix calculations and an
orthogonality statement arising from a pants decomposition.

{\bf Acknowledgements.}  NK was supported by grant JSPS-Kakenhi 26K22243.  PN gratefully acknowledges the University of Tokyo for its hospitality throughout the course of this research.   AI tools were used to improve the language and clarity of the manuscript and to check results.  The authors take full responsibility for the mathematical content and correctness of the results.

\section{The cohomology bundle and the twisted intersection pairing}
\label{sec:characters}\label{sec:topology}

In this section we define the natural bundle of cohomology groups
over the character variety. It is first constructed over
representation space. Conjugation gives equivariant identifications,
allowing it to descend to the character variety.

Given a representation $\rho:\pi_1(S)\to\SL(2,\R)$, its associated
rank-two real local system is
\[
 \V_\rho=\widetilde S\times_\rho\R^2\to S.
\]
The standard symplectic form on $\R^2$,
\begin{equation}\label{eq:omega}
 \omega(u,v)=\det(u,v),
\end{equation}
is $\SL(2,\R)$-invariant and hence defines a parallel symplectic
form on $\V_\rho$. We use $\V_\rho$ for this real local system
and $L$ for a holomorphic spin line bundle. When $S$ is closed
and $\rho$ is Fuchsian, the corresponding spin line satisfies
$L^\vee\cong\V_\rho$ as smooth real vector bundles. In
\cite{NorEnu}, $\V_\rho$ is denoted by $T_S^{1/2}$.

\subsection{The cohomology bundle}

A local system is \emph{irreducible} if its holonomy representation
has no nonzero proper invariant subspace. A Fuchsian representation
$\rho\in\cF$ is irreducible: an invariant line in $\R^2$ would
give a common fixed point of its projective holonomy on
$\partial\HH^2\simeq\mathbb{RP}^1$, which is impossible for a
hyperbolic surface of type $(g,n)$ with $2g-2+n>0$.  We use a compact core of $S$ when forming relative homology, with
a boundary circle around each puncture, and continue to denote it
by $S$. 

\begin{lemma}\label{lem:dimension}
For an irreducible rank-two local system $\V_\rho$ associated to
an $\SL(2,\R)$ representation,
\[
 H^0(S;\V_\rho)=H_0(S;\V_\rho)=0,
 \qquad
 \dim H_1(S;\V_\rho)
 =\dim H_1(S,\partial S;\V_\rho)=4g-4+2n.
\]
\end{lemma}
\begin{proof}
The zeroth cohomology of a local system is the space of global
flat sections, hence
\[
 H^0(S;\V_\rho)
 =\{v\in\R^2:\rho(\gamma)v=v
       \text{ for all }\gamma\in\pi_1(S)\}.
\]
A nonzero such vector would span an invariant line, contradicting
irreducibility. Thus $H^0(S;\V_\rho)=0$. The symplectic form
identifies $\V_\rho$ with its dual, so
\[
 H_0(S;\V_\rho)^\vee
 \cong H^0(S;\V_\rho^\vee)
 \cong H^0(S;\V_\rho)=0.
\]
If $n>0$, the surface retracts onto a finite graph, so its second
homology and cohomology vanish. If $n=0$, the same vanishing
follows from Poincar\'e duality. The twisted Euler characteristic
therefore gives
\[
 \dim H_1(S;\V_\rho)=-2\chi(S)=4g-4+2n.
\]
Duality between homology and cohomology, together with
Poincar\'e--Lefschetz duality, gives the remaining dimensions.
\end{proof}

We now construct the smooth bundle.  The Fuchsian locus consists of
lifts of the holonomy of marked hyperbolic structures of type $S$,
with orientation-preserving markings and the prescribed peripheral
classes.  Let $\cR_{g,\sigma}(\mathbf L)$
be the representation locus lying over $\cF_{g,\sigma}(\mathbf L)$,
and choose a finite cell decomposition of $(S,\partial S)$.  

Let $ \widetilde S\to S$
be the universal cover. Then $C_k(\widetilde S)$ is a free module
over $\Z[\pi_1(S)]$, and the boundary maps have
coefficients in this group ring. The twisted complex is
\[
 C_*(S;\V_\rho)
 =C_*(\widetilde S)
   \otimes_{\Z[\pi_1(S)]}\R^2_\rho,
\]
where $C_*(\widetilde S)$ is regarded as a right module via
$c\cdot\gamma=\gamma^{-1}c$, and $\R^2_\rho$ carries the left
action defined by $\rho$. Consequently, each $2\times2$ block of
a twisted boundary map has the form
\[
 \sum_{\gamma\in\pi_1(S)}n_\gamma\rho(\gamma),
 \qquad n_\gamma\in\Z,
\]
where the sum is finite. These matrices depend algebraically,
and hence smoothly, on $\rho$ since multiplication and inversion in
$\SL(2,\R)$ are polynomial in the matrix entries.

The chain spaces form
trivial bundles $\cC_k=\cR_{g,\sigma}(\mathbf L)\times\R^{2m_k}$, where $m_k$ is the number of cells of dimension $k$, with a smooth complex
\[
 0\to\cC_2\xrightarrow{\partial_2}\cC_1
   \xrightarrow{\partial_1}\cC_0\to0.
\]
The vanishing of $H_2$ and $H_0$ implies that $\partial_2$ is
injective and $\partial_1$ is surjective. Thus the cycle and
boundary spaces form smooth subbundles $\ker\partial_1$ and $\im\partial_2$ of $\cC_1$,
and their quotient $\ker\partial_1/\hspace{-.6mm}\im\partial_2$
is a smooth vector bundle over $\mathcal R_{g,\sigma}(\mathbf L)$ of rank
$4g-4+2n$.  Conjugation acts equivariantly on this complex and its homology.

Multiplication by $A\in\SL(2,\R)$ identifies the complexes for $\rho$ and $A\rho A^{-1}$. The central element $-I$ fixes $\rho$ by conjugation but acts as $-I$ on $\V_\rho$ and its homology.  We retain this spin automorphism.  Bundle statements over the Fuchsian locus and spin moduli refer to the corresponding orbifold bundles, including their isotropy actions.

\begin{definition}\label{def:cohomology-bundle}
The bundle $ \ker\partial_1/\hspace{-.6mm}\im\partial_2\to
 \mathcal R_{g,\sigma}(\mathbf L)$
descends to the \emph{spin cohomology bundle}
\[
 \Xi_{g,\sigma}(\mathbf L)
 \longrightarrow\cF_{g,\sigma}(\mathbf L),
\]
a real vector bundle of rank $4g-4+2n$ with fibre
\[
\Xi_{g,\sigma}(\mathbf L)_{[\rho]}
 \cong H_1(S;\V_\rho).
\]
\end{definition}
By Poincar\'e--Lefschetz duality, its fibres are also naturally
identified with $H^1(S,\partial S;\V_\rho)$, the cohomology of
the locally constant sheaf of flat sections of $\V_\rho$, justifying the terminology spin cohomology bundle.
The terminology  is further
motivated by the spin Eichler--Shimura correspondence below,
which relates this local-system cohomology to the sheaf
cohomology of the holomorphic spin bundle.

\subsection{The twisted intersection pairing}

The symplectic form $\omega$ gives the twisted intersection pairing
\begin{equation}\label{eq:perfect-intersection}
 I_\rho^{\mathrm{rel}}:
 H_1(S;\V_\rho)\otimes H_1(S,\partial S;\V_\rho)\to\R,
\end{equation}
which is perfect by Poincar\'e--Lefschetz duality. For transverse
representatives its value is
\begin{equation}\label{eq:twisted-intersection}
 I_\rho^{\mathrm{rel}}(a,b)
 =\sum_{p\in a\cap b}\epsilon_p\,\omega(a(p),b(p)),
\end{equation}
where $\epsilon_p$ is the oriented intersection sign and the
coefficients are transported to the fibre over $p$. Suppress $\rho$ from the notation when no ambiguity arises.  With
\[
 j_*:H_1(S;\V)\to H_1(S,\partial S;\V),
\]
the pairing in the introduction is
\begin{equation}\label{eq:homology-Q}  
 I_\rho(a,b)=I_\rho^{\mathrm{rel}}(a,j_*b).
\end{equation}
Interchanging two absolute cycles reverses both the intersection
sign and the symplectic form on coefficients, so $I_\rho$ is symmetric.

\begin{lemma}\label{prop:kernel}
The kernel of $I_\rho$ is
\[
 \ker I_\rho=\ker j_*
 =\im\{H_1(\partial S;\V)\to H_1(S;\V)\}
 =V_\partial.
\]
Consequently $I_\rho$ induces a nondegenerate symmetric form
$Q_\rho$ on $H_1(S;\V)/V_\partial$.
\end{lemma}
\begin{proof}
By symmetry, $I_\rho(a,b)=I_\rho^{\mathrm{rel}}(b,j_*a)$. 
Perfection of~\eqref{eq:perfect-intersection} shows that this
vanishes for every $b$ exactly when $j_*a=0$. The exact sequence
of the pair identifies this kernel with $V_\partial$. The
induced form on the quotient by its kernel is nondegenerate.
\end{proof}

\subsection{Boundary cycles and the quotient bundle}
For a boundary circle $C$ with holonomy $T$,
\[
 \begin{aligned}
 H_1(C;\V)=H^0(C;\V)&=\ker(T-I),\\
 H_0(C;\V)=H^1(C;\V)&=\coker(T-I).
 \end{aligned}
\]
Thus $C$ is acyclic precisely when $T$ has no eigenvalue $1$. In particular, every positive-length geodesic boundary is acyclic, as is a Neveu--Schwarz cusp. A Ramond cusp has nontrivial positive unipotent holonomy and contributes one dimension to each boundary group. This leads to the following corollary.
\begin{corollary}\label{cor:NS-nondegenerate}
If there are no Ramond cusps, $j_*$ is an isomorphism and
$I_\rho$ is nondegenerate on $H_1(S;\V)$. 
\end{corollary}
\begin{proof}
Both adjacent boundary groups in the exact sequence of the pair
vanish. Apply Lemma~\ref{prop:kernel}.
\end{proof}

Let $R$ be the set of Ramond cusps and put $r=|R|$. Since
$H_2(S,\partial S;\V)\cong H^0(S;\V)=0$ and $H_0(S;\V)=0$,
the exact sequence of the pair gives
\begin{equation}\label{eq:boundary-sequence}
 0\to H_1(\partial S;\V)\to H_1(S;\V)
 \xrightarrow{j_*}H_1(S,\partial S;\V)
 \to H_0(\partial S;\V)\to0.
\end{equation}
The boundary groups form smooth bundles of rank $r$ since their
boundary maps are the constant-rank matrices $T-I$.
The boundary-cycle map is smooth and injective, so its images
$V_\partial$ form a smooth rank-$r$ subbundle of
$\Xi_{g,\sigma}(\mathbf L)$. 
Under our boundary assumptions
this is also the subbundle $V_\partial$ of Ramond cusp boundary cycles.

\begin{definition}\label{def:quotient-bundle}
Define
\[
 \widehat E_{g,\sigma}(\mathbf L)
 :=\Xi_{g,\sigma}(\mathbf L)/V_\partial.
\]
Its fibre at $[\rho]$ is $H_1(S;\V_\rho)/V_\partial$, and its
real rank is
\begin{equation}\label{eq:reduced-rank}
 N=4g-4+2n-r.
\end{equation}
When $r=0$, it is the full spin cohomology bundle.
\end{definition}

The cell decomposition construction expresses the pairing \(I_\rho\) through finite sums and products of holonomy matrices, so it
depends smoothly on $\rho$, and
therefore induces a smooth nondegenerate symmetric form $Q_\rho$
on the quotient bundle. Its positivity will be proved in
Section~\ref{sec:shimura}.

\begin{proposition}\label{prop:naturality}
An orientation-preserving diffeomorphism $f:S\to S'$ and an
isomorphism $\V\cong f^*\V'$ preserving the symplectic forms on fibres
preserve $I^{\mathrm{rel}}$, $I$, and the boundary-cycle subspaces,
and induce an isometry for $Q$ on the quotients. These
identifications are smooth in families.
\end{proposition}
\begin{proof}
The diffeomorphism preserves oriented intersection signs, and the
coefficient isomorphism preserves $\omega$, so the sums
in~\eqref{eq:twisted-intersection} agree. The maps $j_*$ and
inclusion of boundary cycles are natural, giving the assertions
for $I$, $V_\partial$, and $Q$. Smoothness follows from the
cell decomposition constructions above.
\end{proof}

For a left action on marked representations we use
$[f]\cdot[\rho]=[\rho\circ f_*^{-1}]$, with boundary labels
preserved. Spin lifts of these maps give the action on the
orbifold bundles. 

\subsection{The cohomological realisation}
We will later use the
cohomological description of the twisted homology given by Poincaré–Lefschetz duality. Write
\[
 j^*:\Hrel\to\Habs.
\]
Relative cup product and $\omega$ define
\begin{equation}\label{eq:relative-pairing}
 \mathscr I_\rho(a,b)
 =\big\langle\omega_*(a\smile b),[S,\partial S]\big\rangle
 =\int_S\omega(\alpha\wedge\beta),
 \qquad a,b\in\Hrel.
\end{equation}
Relative representatives may be chosen to vanish in collars of
the boundary. Poincar\'e--Lefschetz duality identifies this form
with $I_\rho$ on $H_1(S;\V)$ and identifies $j^*$ with $j_*$
under the respective duality isomorphisms. 

The corresponding construction with a symmetric coefficient
pairing gives the symplectic form on relative character
varieties, generalising Goldman's result---see \cite[Section~3]{GHJW}.

Hence
\begin{equation}\label{eq:parabolic}
 \begin{split}
 H_1(S;\V_\rho)/V_\partial
 &\cong\Hrel/\ker j^*\cong\im j^*\\
 &=\ker\{H^1(S;\V_\rho)\to H^1(\partial S;\V_\rho)\}.
 \end{split}
\end{equation}
This kernel is also known as the parabolic cohomology group---see \cite[Section~6]{WeiRem}.  
The quotient bundle is thus a subbundle of the absolute cohomology bundle.
Under this identification the intersection form is,
\begin{equation}\label{eq:parabolic-cup}
Q(u,v)
 =\big\langle\omega_*(\widetilde u\smile v),[S,\partial S]\big\rangle,
 \qquad j^*\widetilde u=u.
\end{equation}
It is independent of the lift because $\ker j^*$ is the kernel
of the relative form. If the boundary is acyclic, $j^*$ is
invertible and
\begin{equation}\label{eq:absolute-pairing}
Q(u,v)
 =\big\langle\omega_*((j^*)^{-1}u\smile v),[S,\partial S]\big\rangle,
 \qquad u,v\in\Habs.
\end{equation}

For the cusp calculation, let $\alpha,\beta$ be closed 
forms representing classes in the kernel of the restriction map \eqref{eq:parabolic}. Their restrictions to the
boundary are exact. With $i:\partial S\to S$, choose
$u_\alpha$ such that $D_\partial u_\alpha=i^*\alpha$.
Subtracting the differential of a cutoff extension gives a
relative lift, and Stokes' theorem gives
\begin{equation}\label{eq:boundary-correction}
Q([\alpha],[\beta])
 =\int_S\omega(\alpha\wedge\beta)
  -\int_{\partial S}\omega(u_\alpha,i^*\beta).
\end{equation}
Two primitives differ by a parallel section, whose pairing with
the exact form $i^*\beta$ integrates to zero. On a noncompact
surface the same identity holds on truncations and if the boundary
term tends to zero, the pairing is the integral over the whole
surface.

\section{Spin Eichler--Shimura and positivity}
\label{sec:shimura}

For the adjoint representation, the symmetric coefficient form and
the degree-one cup product produce Goldman's alternating pairing.
For the standard representation, the alternating coefficient form
$\omega$ instead produces a symmetric pairing. The comparison with
holomorphic differentials below is the spin analogue of the
Eichler--Shimura calculation in~\cite{GolSym}. For closed surfaces, the
correspondence for the standard representation is the case \(n=1\) of
the Eichler--Shimura isomorphism described in
\cite[Section~4.2]{SaiGen}.

Sections~\ref{holspace}, \ref{cusps}, and \ref{EichShim} concern the
cuspidal locus, where the equivariant-form construction has a
holomorphic interpretation in terms of spin differentials. The
pointwise formulas of Section~\ref{equiv} remain valid for Fuchsian
surfaces with geodesic boundary, although the global Petersson and
period-map interpretation is used only on the cuspidal locus.

There are two equivalent ways in which the spin structure determines the
allowed polar behaviour of the $3/2$-differentials.  In the algebro-geometric
description, one works on a twisted curve
$p:\mathcal C\to C$ with $\mathbb Z_2$ isotropy at the marked points.
The isotropy action of the spin line $\mathcal L$ distinguishes
Neveu--Schwarz from Ramond points and, after passage to the coarse curve,
determines the twists appearing in \eqref{eq:coarse-spin} and \eqref{eq:cubicspace} below.  
Thus the orbifold structure records directly which marked points may
contribute poles to a $3/2$-differential.

The same information is visible analytically from the cuspidal
automorphic forms associated with the lift
$\rho:\pi_1(S)\to\SL(2,\mathbb R)$.  Near a cusp, the sign of the
peripheral lift determines whether the coefficient $f$ of
$f(z)(dz)^{3/2}$ is periodic or anti-periodic.   Hence the
orbifold isotropy of the twisted curve and the Fourier behaviour of
cuspidal automorphic forms are two descriptions of the same local spin
monodromy, and both lead to the space of sections in \eqref{eq:cubicspace}.

\subsection{The holomorphic space at closed and cuspidal structures}  \label{holspace}
Let $C$ be the compactification of a complete finite-area hyperbolic spin
surface with puncture divisor $D$ for $\deg D=n$.  For a closed surface $D=\emptyset$.   The cotangent space of $\M_{g,n}$ is naturally identified with the vector space of meromorphic quadratic differentials with simple poles, 
\[T^*_{C}\M_{g,n}\cong H^0(C,K_C^{\otimes2}(D)).\]
The Weil--Petersson pairing on $H^0(C,K_C^{\otimes2}(D))$ converges, due to the behaviour of the hyperbolic metric at cusps.  In a local coordinate $z$ around a cusp, the hyperbolic metric and quadratic differential are given by $h\sim\frac{|dz|^2}{|z|^2(\log|z|)^2}$, $\eta=\frac{f(z)dz^{2}}{z}$ for $f(z)$ holomorphic, so the local contribution to the pairing behaves like
$\int_{|z|<\epsilon}(\log|z|)^2|dz|^2\sim\int_0^\epsilon(\log r)^2 rdr<\infty.$
Over spin surfaces we replace meromorphic quadratic differentials with meromorphic (3/2)-differentials, although their pole behaviour at each cusp now depends on the  Neveu--Schwarz or Ramond  type of the cusp.  We write 
\[D=D_{\NS}+R\] 
for the divisor consisting of the Neveu--Schwarz and Ramond punctures.

We define a spin bundle to be a line bundle \(L\) satisfying
\begin{equation}\label{eq:coarse-spin}  
L^{\otimes2}\cong K_C(R).
\end{equation}
The space of meromorphic \((3/2)\)-differentials we consider is
\begin{equation}\label{eq:cubicspace}
H^0\bigl(C,K_C\otimes L(D_{\NS})\bigr).
\end{equation}
When $R=0$, this is the space $H^0(C,K_C^{3/2}(D))$ which gives a direct analogue of the 
meromorphic quadratic differentials representing the cotangent space of $\M_{g,n}$.  
By Riemann--Roch, \eqref{eq:cubicspace} has constant complex dimension
\[
2g-2+|D_{\NS}|+\frac{|R|}{2}
=
2g-2+n-\frac{|R|}{2},
\]
and hence forms a vector bundle over each component with fixed Neveu--Schwarz and Ramond types.

The twists by \(R\) in \eqref{eq:coarse-spin} and by \(D_{\NS}\) in \eqref{eq:cubicspace}, and hence the different pole behaviour at the two types of cusp, arise naturally from the following orbifold description, which treats Neveu--Schwarz and Ramond points uniformly, \cite{NorEnu}.  It also follows from the cuspidal automorphic form description in Section~\ref{cusps}.
Let
\[
p:\mathcal C\to C
\]
be the orbifold curve with isotropy group \(\Z_2\) at the marked
points and its coarse curve $C$, and let \(\mathcal D\) denote the divisor of orbifold marked
points, so that
\begin{equation} \label{orbdiv}
p^*D=2\mathcal D,\qquad
p_*\mathcal O_\cc(\mathcal D)=\mathcal O_C,
\qquad
p_*\mathcal O_\cc(2\mathcal D)=\mathcal O_C(D).
\end{equation}
The pushforwards use the subrings of $\Z_2$-invariants.  Put $x=z^2$ so that locally $\mathcal O_C(U)=\C[x]$ and $\mathcal O_\cc(\tilde{U})=\C[z]$, then the subrings of $\Z_2$-invariants are  given by 
\[\mathcal \C[x]=\C[z^2]\subset z^{-1}\C[z],\qquad x^{-1}\C[x]\subset z^{-2}\C[z].\] 
The second pushforward also follows from \(p_*\mathcal O_{\mathcal C}\cong\mathcal O_C\) and the projection formula \(p_*p^*F\cong F\) for every divisor \(F\subset C\).

A spin structure is an orbifold line bundle \(\mathcal L\) satisfying
\[
\mathcal L^2\cong\omega_{\mathcal C}(\mathcal D).
\]
The isotropy group acts nontrivially on the fibre of \(\mathcal L\)
at Neveu--Schwarz points and trivially at Ramond points.  An orbifold line bundle is determined by its coarse line bundle and local isotropy at each orbifold point.  Hence, for $L=p_*\mathcal L$ we have
\begin{equation}\label{pullb}
\mathcal L\cong
p^*L\otimes\mathcal O(\mathcal D_{\NS}),
\end{equation}
since $p_*(p^*L\otimes\mathcal O(\mathcal D_{\NS}))=p_*\mathcal L$ and the isotropy action on both sides of \eqref{pullb} agrees---the pullback \(p^*L\) necessarily has trivial isotropy action, which agrees with the isotropy of $\cl$ at Ramond points, though not at Neveu--Schwarz points.  
Similarly, the coarse line bundle and local isotropy of the canonical bundle gives:
\[
\omega_{\mathcal C}
\cong
p^*K_C\otimes\mathcal O(\mathcal D).
\]

These identities give the coarse spin relation directly. Squaring \eqref{pullb} gives
\[
\mathcal L^2
\cong
p^*L^2\otimes\mathcal O(2\mathcal D_{\NS})
\cong
p^*\bigl(L^2(D_{\NS})\bigr),
\]
whereas
\[
\omega_{\mathcal C}(\mathcal D)
\cong
p^*K_C\otimes\mathcal O(2\mathcal D)
\cong
p^*K_C(D).
\]
Since
\(\mathcal L^2\cong\omega_{\mathcal C}(\mathcal D)\), it follows that
$
L^2(D_{\NS})\cong K_C(D),
$
and hence
$
L^2\cong K_C(R),
$
which is \eqref{eq:coarse-spin}.
Also
\[
\omega_{\mathcal C}\otimes\mathcal L
\cong
p^*(K_C\otimes L)\otimes
\mathcal O(\mathcal D+\mathcal D_{\NS}).
\]
By the projection formula,
\[
p_*(\omega_{\mathcal C}\otimes\mathcal L)
\cong
(K_C\otimes L)\otimes
p_*\mathcal O(\mathcal D+\mathcal D_{\NS})\cong
K_C\otimes L(D_{\NS})
\]
which uses the pushforwards in \eqref{orbdiv} on Ramond points, which appear with coefficient \(1\), and Neveu--Schwarz points, which appear with coefficient \(2\).  Taking global sections gives
\[
H^0(\mathcal C,\omega_{\mathcal C}\otimes\mathcal L)
\cong
H^0\bigl(C,K_C\otimes L(D_{\NS})\bigr),
\]
which explains the pole behaviour in \eqref{eq:cubicspace}.


The Petersson pairing on meromorphic $(3/2)$-differentials is 
\begin{equation}\label{hermetricm}
 \langle\eta_1,\eta_2\rangle_{\mathrm{Pet}}
 =\int_{C\setminus D}\frac{\overline{\eta_1}\eta_2}{\sqrt h},
 \qquad \eta_1,\eta_2\in H^0\bigl(C,K_C\otimes L(D_{\NS})\bigr).
\end{equation}
Here $h$ is the complete hyperbolic metric in the conformal class
of $C\setminus D$, and the contraction uses its induced spin
metric. In an upper half-plane coordinate, with
$h=y^{-2}|\dd z|^2$ and $\eta_i=f_i(z)(\dd z)^{3/2}$, this is
\begin{equation}
 \langle\eta_1,\eta_2\rangle_{\mathrm{Pet}}
 =\int_{C\setminus D}2y\,\overline{f_1}f_2\,\dd x\,\dd y.
\end{equation}
For $D=\emptyset$ it specialises to \eqref{hermetric}. Convergence at both cusp types follows from a local argument in \cite{NorEnu} analogous to that for meromorphic quadratic differentials, and is also seen directly from the automorphic-form description below.

\subsection{Equivariant forms and the pointwise pairing}  \label{equiv}
Goldman \cite{GolSym} relates quadratic differentials to twisted cocyles of the rank-three local system $\mathrm{Ad}_\rho$ for $\rho:\pi_1(S)\to PSL(2,\R)$ and the adjoint representation $PSL(2,\R)\curvearrowright \mathfrak{sl}(2,\R)$.  He identifies $\mathfrak{sl}(2,\R)$ with the quadratic vector fields on upper half space $\HH$.  Explicitly, there is a Lie algebra isomorphism
\[ \mathfrak{sl}(2,\R)\cong (az^2+bz+c)(\partial/\partial z),\quad (a,b,c)\in\R^3.\] 

The sheaf of locally constant sections of the complexification $\mathrm{Ad}_\rho\otimes\C$ is the sheaf of germs of quadratic vector fields over  $\mathbb P^1$.  

The evaluation map $Z:\mathfrak{sl}(2,\C)\longrightarrow T_z\mathbb P^1$ is naturally a section of
\[
\mathfrak{sl}(2,\C)^*\otimes T\mathbb P^1.
\]
In the basis $z^2\partial_z$, $z\partial_z$, $\partial_z$
of \(\mathfrak{sl}(2,\C)\), evaluation is represented in the dual basis by
\[
Z=
\begin{pmatrix}z^2\\z\\1\end{pmatrix}\partial_z.
\]
Multiply by a holomorphic quadratic differential
\[
Q=\xi(z)\,dz^2
\]
which contracts the tangent-vector factor with one \(dz\), and
determines the equivariant $\mathfrak{sl}(2,\C)^*$-valued one-form
\[
 \alpha_Q
 =\xi(z)\begin{pmatrix}z^2\\ z\\ 1\end{pmatrix}\dd z.
\]
The Killing form $B$ identifies the dual adjoint representation with the
adjoint representation, and Goldman shows that
\[
 \langle Q,\Psi\rangle_{\mathrm{WP}}
 =\frac{i}{2}\int_S
 B\bigl(\overline{\alpha_Q}\wedge\alpha_\Psi\bigr).
\]
See also \cite[\S6]{KawTop}.  Thus the Petersson pairing of quadratic differentials is recovered from
the cup-product pairing on
$H^1(S;\mathfrak{sl}(2,\R)_{\mathrm{Ad}\rho})$, and its imaginary part gives
Goldman's symplectic form on the Fuchsian locus.  

For finite-area hyperbolic complete surfaces with cusps, the corresponding
identification uses parabolic cohomology and recovers the
Weil--Petersson symplectic form---see
\cite[Corollary~3]{TakKaw}. The quadratic differentials are
allowed simple poles at the punctures.

The lift of a holomorphic quadratic differential $Q=\xi(z)\,dz^2$ on \(S=\mathbb H/\Gamma\) to \(\mathbb H\) satisfies 
$\xi(\gamma z)\,d(\gamma z)^2=\xi(z)\,dz^2$,
so \(\xi\) is a holomorphic automorphic form of weight 4:
\[
\xi(\gamma z)=(cz+d)^4\xi(z),\quad \gamma=\left(\begin{matrix}a&b\\c&d\end{matrix}\right)\in PSL(2,\R).
\]
Similarly, a quadratic vector field, respectively a 1-form, lifts to a holomorphic automorphic form of weight -2, respectively 2.  The equivariant $\mathfrak{sl}(2,\C)^*$-valued \(1\)-form $\alpha_Q$ constructed as a product  of a quadratic differential, the dual of a quadratic vector field, and a 1-form yields
\[
\underbrace{\xi}_{+4}
\;\underbrace{(z^2,z,1)^t}_{-2}
\;\underbrace{dz}_{-2}
\]
These weights sum to zero, leaving precisely the dual adjoint action of $PSL(2,\R)$ on $\mathfrak{sl}(2,\R)$, or equivalently, via the Killing form, the adjoint action on $\mathfrak{sl}(2,\R)$. The spin analogue in \eqref{spinwts} below similarly leaves the standard action of $SL(2,\R)$ on $\R^2$.

\subsubsection{Spin construction}
The standard representation $\SL(2,\R)\curvearrowright\R^2$ is identified with the space of linear
half-vector fields on $\HH$ by
\[
 \binom uv
 \longmapsto
 (u-zv)\left(\frac{\partial}{\partial z}\right)^{1/2}.
\]
Thus
\[
 \R^2\cong
 \left\{
 (az+b)\left(\frac{\partial}{\partial z}\right)^{1/2}
 :a,b\in\R
 \right\}.
\]
The spin lift specifies the transformation of
$(\partial/\partial z)^{1/2}$. In the projective coordinates supplied
by the uniformisation, the sheaf of parallel sections of
$\V_\C:=\V_\rho\otimes_\R\C$ is therefore identified with the sheaf
of germs of linear half-vector fields with complex coefficients.

First suppose that the quotient $C=\HH/\Gamma$ is closed, and let
$L^{\otimes2}\cong K_C$ be its spin line bundle. Evaluation defines
a holomorphic bundle map
\[
 Z:\V_\C\longrightarrow L^\vee=T_C^{1/2},
\]
where $\V_\C$ carries its flat holomorphic structure. Equivalently,
\[
 Z\in H^0\bigl(C,\V_\C^*\otimes T_C^{1/2}\bigr).
\]
In the dual of the standard basis of $\C^2$, it is represented on
$\HH$ by
\[
 Z=
 \begin{pmatrix}1\\-z\end{pmatrix}
 \left(\frac{\partial}{\partial z}\right)^{1/2}.
\]
Contraction with a holomorphic spin differential
\[
 \eta=f(z)(\dd z)^{3/2}
 \in H^0(C,K_C\otimes L)
\]
gives the equivariant $\V_\C^*$-valued one-form
\[
 \widetilde\alpha_\eta
 :=\eta\cdot Z
 =f(z)\begin{pmatrix}1\\-z\end{pmatrix}\dd z.
\]

The invariant symplectic form $\omega$ identifies the standard
representation with its dual. With the convention
\[
 \omega^\flat(v)=\omega(\,\cdot\,,v),
\]
we have
\[
 \omega^\flat\!\begin{pmatrix}z\\1\end{pmatrix}
 =\begin{pmatrix}1\\-z\end{pmatrix}.
\]
Under this identification, $\widetilde\alpha_\eta$ becomes the
$\V_\C$-valued one-form
\[
 \alpha_f
 :=(\omega^\flat)^{-1}\widetilde\alpha_\eta
 =f(z)\binom z1\dd z,
 \qquad
 \beta_f:=\alpha_f+\overline{\alpha_f}.
\]
The form $\alpha_f$ is closed by holomorphicity. Its periods define
a twisted cocycle and hence a cohomology class
\[
 u_\eta=[\alpha_f]\in H^1(S;\V_\C).
\]
For $\eta=f(z)(\dd z)^{3/2}$ and
$\zeta=g(z)(\dd z)^{3/2}$, direct contraction gives
\[
 \langle\eta,\zeta\rangle_{\mathrm{Pet}}
 =\frac12\int_C
      \omega\bigl(\overline{\alpha_f}\wedge\alpha_g\bigr)
 =\frac12
   \bigl\langle
      \omega_*(\overline{u_\eta}\smile u_\zeta),[C]
   \bigr\rangle.
\]
Thus the Petersson pairing of spin differentials is recovered from
the cup-product pairing with coefficient form $\omega$.
The corresponding real cup-product pairing is symmetric, since
both the degree-one cup product and $\omega$ are alternating.

For a finite-area surface with cusps, the same construction applies
to the meromorphic spin differentials in the space $H^0\bigl(C,K_C\otimes L(D_{\NS})\bigr)$. The decay calculation below shows
that their period classes have trivial boundary restrictions and
that the pairing is again given by the integral over the complete
surface.

The lift of a spin differential to $\HH$ has the form
$\eta=f(z)(\dd z)^{3/2}$. 
In the spin holonomy group, invariance of $\eta$ gives
\[
 f(\gamma z)=(cz+d)^3f(z),\quad \gamma=\left(\begin{matrix}a&b\\c&d\end{matrix}\right)\in SL(2,\R).
\]
Thus $f$ is a holomorphic automorphic form of weight three.
The identities
\[
 \binom{\gamma z}{1}
 =(cz+d)^{-1}\gamma\binom z1,
 \qquad
 \dd(\gamma z)=(cz+d)^{-2}\dd z
\]
show directly that
\[
 \gamma^*\alpha_f=\rho(\gamma)\alpha_f.
\]
The weights of the modular-form are
\begin{equation}  \label{spinwts}
 \underbrace{f}_{+3}
 \;\underbrace{(z,1)^t}_{-1}
 \;\underbrace{\dd z}_{-2}
\end{equation}
which sum to zero, leaving only the standard coefficient action. In particular, $\alpha_f$ descends to a $\V_\C$-valued one-form, and $\beta_f$ is a real closed $\V$-valued one-form.

These real forms are harmonic for the fibre metric
\[
 H_z=\frac1y
 \begin{pmatrix}
  1&-x\\
  -x&x^2+y^2
 \end{pmatrix},
 \qquad
 \gamma^tH_{\gamma z}\gamma=H_z.
\]

For two such forms, direct coefficient contraction gives
\begin{equation}\label{eq:pointwise-petersson}
 \omega(\beta_f\wedge\beta_g)
 =
 8y\,\operatorname{Re}(\overline f g)\,
 \dd x\wedge\dd y.
\end{equation}
Indeed,
\[
 \omega\left(\binom z1,\binom{\bar z}1\right)=2iy,
 \qquad
 \dd z\wedge\dd\bar z=-2i\,\dd x\wedge\dd y,
\]
and the two mixed terms supply the factor $8$. This factor is
fixed by~\eqref{eq:omega} and by the choice of $\beta_f$.

\subsection{Decay at Neveu--Schwarz and Ramond cusps}  \label{cusps}

The lift
\[
\rho:\pi_1(S)\longrightarrow\SL(2,\R)
\]
determines a holomorphic square root of the canonical bundle on the
punctured Riemann surface. Indeed, the lift fixes the sign of the
square root \(cz+d\) of the canonical automorphy factor
\((cz+d)^2\). For a peripheral parabolic element, the negative choice gives Neveu--Schwarz type and the positive choice gives Ramond type, and hence it determines the corresponding local extension of the spin bundle over the compactification $C$---it extends over Neveu--Schwarz points.  

On \(C\setminus D\), sections of \(K_C\otimes L\) correspond to weight-three
automorphic forms for the lift \(\rho\). Conjugate the holonomy of a cusp to \(z\mapsto z+1\) and write \(q=e^{2\pi iz}\).  At a Neveu--Schwarz cusp, a section of
\eqref{eq:cubicspace} has the local expression
\[
\eta=\frac{a(q)}q(\dd q)^{3/2},
\qquad a(q)\ \text{holomorphic},
\]
and since $dq/q=2\pi i\,dz$,
\[
\eta=f(z)(\dd z)^{3/2},
\qquad\text{for}\quad
f(z)\sim q^{1/2}a(q),
\qquad
f(z+1)=-f(z).
\]
At a Ramond cusp, a local frame \(\ell\) of \(L\) satisfies
\(\ell^2=\dd q/q\) by \eqref{eq:coarse-spin}. Since
\eqref{eq:cubicspace} allows no additional pole there,
\[
\eta=a(q)\,\dd q\,\ell
     =a(q)\,\dd q\left(\frac{\dd q}{q}\right)^{1/2},
\]
so
\[
f(z)\sim q\,a(q),
\qquad
f(z+1)=f(z).
\]
The square roots are interpreted using the chosen spin lift. Thus
$f(z)=O(q^{1/2})$ at a Neveu--Schwarz cusp and $f(z)=O(q)$ at a Ramond cusp.  In particular, \(f\) decays exponentially as \(y\to\infty\) at
either cusp type, and
\[
\int_{\substack{0\le x\le1\\y>y_0}}
y|f(z)|^2\,\dd x\,\dd y<\infty.
\]

The extra factor \(\binom z1\) in \(\beta_f\) has only polynomial
growth. The decay of \(\beta_f\) gives an equivariant primitive near each cusp, so \([\beta_f]\) restricts trivially to every peripheral circle and hence lies in the kernel of the restriction map
\eqref{eq:parabolic}. Moreover, the boundary terms in \eqref{eq:boundary-correction} 
tend to zero. Thus the pairing of these classes is the integral of \eqref{eq:pointwise-petersson} over the complete surface, for either cusp type.

\subsection{Spin Eichler--Shimura isomorphism}  \label{EichShim}

\begin{theorem}\label{thm:Shimura}
For a finite-area complete spin
hyperbolic surface, the (normalised) 
period map
\begin{equation}\label{eq:period-map}
 \cP:H^0\bigl(C,K_C\otimes L(D_{\NS})\bigr)\to H^1(S;\V),
 \qquad \eta=f(z)(\dd z)^{3/2}\longmapsto
          \frac12[\beta_f]
\end{equation}
is a real-linear isomorphism onto the kernel of the restriction map \eqref{eq:parabolic}, satisfying
\begin{equation}\label{eq:Shimura-pairing}
Q(\cP\eta_1,\cP\eta_2)
 =\operatorname{Re}\langle\eta_1,\eta_2\rangle_{\mathrm{Pet}}.
\end{equation}
Consequently $Q_\rho$ is positive definite on
$H_1(S;\V)/V_\partial$. 
\end{theorem}
\begin{proof}
For closed surfaces the cup product is evaluated directly by
integration. For punctured surfaces, the decay argument just proved
removes the boundary term. Equation~\eqref{eq:pointwise-petersson}
and the factor $1/2$ in~\eqref{eq:period-map} give
\eqref{eq:Shimura-pairing}. In particular,
\[
Q(\cP\eta,\cP\eta)
 =\int_{C\setminus D}2y|f|^2\,\dd x\,\dd y>0
\]
for every nonzero $\eta$. A zero cohomology class pairs to zero,
so the period map is injective.

By~\eqref{eq:coarse-spin}, $\deg L=g-1+r/2$. Serre duality gives
\[
 H^1(C,K_C\otimes L(D_{\NS}))
 \cong H^0(C,L^{-1}(-D_{\NS}))^*=0,
\]
because
\[
 \deg L^{-1}(-D_{\NS})
 =1-g-n+|R|/2\le-\tfrac12(2g-2+n)<0.
\]
Riemann--Roch therefore gives
\[
 \dim_\C H^0\bigl(C,K_C\otimes L(D_{\NS})\bigr)=2g-2+n-|R|/2.
\]
This is half the real dimension of the kernel of the restriction map \eqref{eq:parabolic} by
\eqref{eq:reduced-rank}. Thus the
injective real period map is surjective. The homological statement
follows from the pairing-preserving identification
\eqref{eq:parabolic}.
\end{proof}

\subsection{Proof of Theorem~\ref{thm:main}}  \label{proofthm1}
A corollary of Theorem~\ref{thm:Shimura} is positivity of the pairing $Q$ in the case of boundary geodesics,  leading to the proof of Theorem~\ref{thm:main}.
\begin{corollary}  \label{posgen}
The pairing \eqref{eq:ramond-quotient} defines a positive-definite symmetric form $Q$ on the real vector bundle $\widehat{E}_{g,\sigma}(\mathbf L)\to\cF_{g,\sigma}(\mathbf L)$.
\end{corollary}
\begin{proof}
Positivity on the cuspidal locus follows from
Theorem~\ref{thm:Shimura}.  For a surface with geodesic boundary components $\partial_{\rm geo}S\subset\partial S$, let
\[
\hat{S}=S\cup_{\partial_{\rm geo}S}\overline S
\]
be its oriented double along the positive-length boundary components.
The hyperbolic structure and its spin lift extend to $\hat{S}$.

The local system on every gluing circle is acyclic, since its holonomy
has no eigenvalue equal to $1$.  Hence Mayer--Vietoris gives
\[
H_1(\hat{S};\V_{\hat{\rho}})
\cong
H_1(S;\V_\rho)\oplus H_1(\overline S;\V_{\overline{\rho}}).
\]
See also Proposition~\ref{prop:pants-split}.  If Ramond cusps are present, the corresponding boundary-cycle spaces
decompose in the same way, and therefore the quotients satisfy
\begin{equation}  \label{double}
H_1(\hat{S};\V_{\hat{\rho}})/V_{\hat{\partial}}
\cong
\Big(H_1(S;\V_\rho)/V_{\partial}\Big)
\oplus
\Big(H_1(\overline S;\V_{\overline{\rho}})/V_{\overline{\partial}}\Big).
\end{equation}
The two summands are orthogonal for the twisted intersection pairing,
and its restriction to the first summand is $Q_\rho$.

The double $\widehat S$ has no geodesic boundary and is therefore cuspidal.  By Theorem~\ref{thm:Shimura}, its quotient twisted intersection pairing is positive definite.  Its restriction to $H_1(S;\V_\rho)/V_{\partial}$ is therefore positive definite.
\end{proof}
Theorem~\ref{thm:main} follows from Corollary~\ref{posgen} which gives positivity and Proposition~\ref{prop:naturality} which shows that the metric $Q$ descends from $\widehat{E}_{g,\sigma}(\mathbf L)\to\cF_{g,\sigma}(\mathbf L)$ to the bundle over the spin moduli space  $E_{g,\sigma}(\mathbf L) \to \M^{\mathrm{spin}}_{g,\sigma}(\mathbf L)$.

\begin{remark} \label{contarg}
The doubling argument in Corollary~\ref{posgen} can be replaced by a continuity argument when all Ramond boundary components are cuspidal.  The space of hyperbolic structures with geodesic boundary lengths allowed to vary
in $[0,\infty)$ is path-connected and contains fully cuspidal structures.
Within the corresponding spin component, choose a path
from $\rho$ to the cuspidal locus along which the Neveu--Schwarz
boundary lengths decrease to zero, while all Ramond boundary components
remain cuspidal. Holonomy representatives may be chosen continuously
along this path.
At every point of the path, the Neveu--Schwarz peripheral systems are
acyclic, while the Ramond
boundary-cycle subspace has fixed dimension $|R|$. Hence the quotient
spaces $H_1(S;\V_\rho)/V_\partial$
form a continuous vector bundle of fixed rank along the path, equipped
with the continuous nondegenerate symmetric form $Q_\rho$. Its
signature is therefore constant. At the cuspidal endpoint,
$Q_\rho$ is positive definite by Theorem~\ref{thm:Shimura}, and hence
it is positive definite along the entire path. 
\end{remark}
On a positive-length Ramond boundary circle $B$, the peripheral
holonomy $T$ has no eigenvalue $1$, so
$H_1(B;\V_\rho)=0$. Each Ramond cusp replaced by a
geodesic boundary therefore decreases $\dim V_\partial$ by one and
increases the rank of $H_1(S;\V_\rho)/V_\partial$ by one. The quotient
spaces thus fail to form a vector bundle of fixed rank along a path
that opens a Ramond cusp, so the signature argument in
Remark~\ref{contarg} does not apply.  Stanford and Witten distinguish Ramond geodesic boundary components from Ramond punctures and produce a supergeometry argument for the vanishing of the
 super volumes in the former case~\cite[Appendix~A.3]{SWiJTG}.

The doubling argument is used to produce a canonical metric connection on $E_{g,\sigma}(\mathbf L)$.
When \(E_{g,\sigma}(\mathbf L)\) is equipped with an orientation, the connection defines an Euler form \(e(E,\nabla)\). Taking the top-degree part of \(e(E,\nabla)\exp(\omega_{\mathrm{WP}})\) gives a differential form, or measure, over the spin Fuchsian locus.  

\begin{proposition}\label{prop:projected-connection}
Inclusion of \(S\) into its double induces an isometric embedding
\[H_1(S;\V_\rho)/V_{\partial}\hookrightarrow H_1(\hat{S};\V_{\hat{\rho}})/V_{\hat{\partial}}
\]
for the twisted intersection pairing metrics.  Let
\(\widehat\nabla^{\rm Ch}\) denote the Chern connection over the Fuchsian locus of the double and let \(P\) be orthogonal
projection onto the image of \(\overline H_1(S;\V)\).  Then
\[
\nabla=P\widehat\nabla^{\rm Ch}
\]
defines a natural metric connection on  $E_{g,\sigma}(\mathbf L) \to \M^{\mathrm{spin}}_{g,\sigma}(\mathbf L)$.

\end{proposition}

\begin{proof}
Represent the two summands in \eqref{double} by twisted cycles
supported in the interiors of the respective halves. Cycles from
different halves are disjoint, so their twisted intersection
pairing is zero. For two cycles in the same half, the local
intersection signs and the symplectic pairings of their coefficients
are unchanged by inclusion. Thus the twisted intersection form on
the double restricts to the form on each half. These identities
descend to the quotients by the peripheral cycle subspaces, so
\eqref{double} is orthogonal and the inclusion of the summand
corresponding to $S$ is isometric.

By Theorem~\ref{thm:Shimura}, the twisted intersection metric on the
double is the real part of the Petersson metric under the period
isomorphism. Hence $\widehat\nabla^{\rm Ch}$ is compatible with the
twisted intersection metric, and its orthogonal projection is
compatible with the induced metric on the summand corresponding
to $S$.
\end{proof}

It remains to find a description of the connection intrinsic to the character variety.  This can be achieved for its symmetric part.
In a local frame with Gram matrix \(G\) and connection matrix \(A\), since $dG=A^tG+GA$, we have
\[
\operatorname{Sym}_G(A)=\frac12G^{-1}dG.
\]
This leaves open the problem of determining an intrinsic expression for the skew symmetric part of the natural connection $\nabla$.

\section{Fatgraphs as coordinate models}\label{sec:graph}

In this section we give an explicit formula for the pairing via a fatgraph model of the cohomology introduced in \cite{NorEnu, NorSpi}. This section concerns $n>0$ since a closed surface does not retract onto a graph.  For related constructions of algebraic invariants from marked fatgraphs, together with their comparison under Whitehead moves, see \cite{BKPCan}.

\subsection{Twisted chains and signed half-edge values}

Choose a marked fatgraph spine \(\Gamma\subset S\) and symplectic frames of $\V$ at its vertices. A graph connection assigns an element $g_e\in SL(2,\R)$ to each oriented edge $e$ of $\Gamma$, with
\[
g_{\bar e}=g_e^{-1},
\]
modulo gauge transformations at the vertices---see \cite[Sections~2 and~4]{FRoPoi}.  We choose an arbitrary orientation of each edge of $\Gamma$ so that the connection is represented by an element of $SL(2,\R)^E$, with gauge transformations acting by
\[
g_e\longmapsto h_{e_+}g_eh_{e_-}^{-1},
\]
for $e_+$ and $e_-$ the head and tail of $e$.

For a maximal tree $T\subset\Gamma$, any graph connection can be gauge transformed so that $g_e=I$ for all $e\in T$. Collapsing $T$ then identifies the remaining data with a homomorphism
\[
\rho:\pi_1(S)\longrightarrow\SL(2,\R)
\]
defined up to conjugacy.

A graph connection is equivalently a groupoid cocycle on the cell decomposition. For explicit descriptions of hyperbolic holonomy by groupoid cocycles, including their lifts to \(\SL(2,\R)\), see \cite{KawTop}.

The twisted homology boundary map is given by
\[
 C_1(\Gamma;\V)\xrightarrow{\partial_\rho}C_0(\Gamma;\V),
 \qquad
 (\partial_\rho\xi_e)_{e_-}=-\xi_e,
 \quad (\partial_\rho\xi_e)_{e_+}=g_e\xi_e.
\] 
A loop edge contributes both terms at its vertex. Put
\begin{equation}\label{eq:W}
 W_\Gamma=\ker\partial_\rho=H_1(\Gamma;\V)
 \cong H_1(S;\V).
\end{equation}
Since the graph has no two-chains, its twisted cycles are already its homology. Its zero-th homology vanishes by irreducibility, as in Lemma~\ref{lem:dimension}.

At a vertex \(v\), write \(a_{v,1}(\xi),\ldots,a_{v,k}(\xi)\) for its signed contributions in positive cyclic order. The cycle condition is
\begin{equation}\label{eq:cocycle}
 \sum_{i=1}^k a_{v,i}(\xi)=0.
\end{equation}
For example, an outgoing half-edge contributes \(-\xi_e\) and an incoming half-edge contributes \(g_e\xi_e\). All vertex formulas below use these signed contributions.

Poincar\'e--Lefschetz duality gives
\begin{equation}\label{eq:PD}
 \PD:\Hrel\xrightarrow{\sim}H_1(S;\V)\cong W_\Gamma.
\end{equation}
When the boundary is acyclic, the identification of the ordinary
cohomology fibre with the graph solution space is
$\PD\circ(j^*)^{-1}$. In general the graph space is not ordinary
cohomology with its boundary directions forgotten.
By Lemma~\ref{lem:dimension},
$\dim_\R W_\Gamma=4g-4+2n$ on the Fuchsian locus.

\subsection{The vertex expression for the metric}
\begin{definition}\label{def:Q}
For a trivalent fatgraph and \(\xi\in W_\Gamma\), define
\begin{equation}\label{eq:q-trivalent}
 q_\Gamma(\xi)=\sum_{v\in V(\Gamma)}
       \omega(a_{v,1}(\xi),a_{v,2}(\xi)).
\end{equation}
The corresponding symmetric bilinear form which satisfies $Q_\Gamma(\xi,\xi)=q_\Gamma(\xi)$ is
\begin{equation}\label{eq:Q-polarised}
 Q_\Gamma(\xi,\eta)=\frac12\sum_v
 \bigl[\omega(a_{v,1}(\xi),a_{v,2}(\eta))
       +\omega(a_{v,1}(\eta),a_{v,2}(\xi))\bigr].
\end{equation}
\end{definition}

\begin{proposition}\label{prop:well-defined}
The form \(Q_\Gamma\) is symmetric, independent of the starting half-edge in the cyclic order, and invariant under symplectic changes of vertex frames and changes of edge orientation. 
\end{proposition}
\begin{proof}
If \(a+b+c=0\), then
\[
 \omega(a,b)=\omega(-b-c,b)=\omega(b,c)=\omega(-a-c,c)=\omega(c,a).
\]
This proves cyclic independence for the quadratic form \(q_\Gamma\), hence for \(Q_\Gamma\). Symmetry follows by construction. Under a gauge transformation \(k_v\in\SL(2,\R)\), every signed vector at \(v\) is multiplied by \(k_v\), which preserves \(\omega\). More explicitly,
\[
 g_e\longmapsto k_{e_+}g_ek_{e_-}^{-1},
 \qquad \xi_e\longmapsto k_{e_-}\xi_e.
\]
Reversing an edge replaces \((g_e,\xi_e)\) by \((g_e^{-1},-g_e\xi_e)\), while its signed contributions at the two vertices are unchanged.
\end{proof}

It is useful to define the same form on a nontrivalent fatgraph spine. At a vertex with \(k\) signed values summing to zero, put
\begin{equation}\label{eq:q-highvalence}
 q_v(a_1,\ldots,a_k)=\sum_{1\le i<j\le k}\omega(a_i,a_j)
\end{equation}
and define $q_\Gamma(\xi)=\sum_vq_v(\xi)$ (where $q_v(\xi)=q_v(a_1,\ldots,a_k)$).
For $k=3$ this equals $\omega(a_1,a_2)$, so this agrees with \eqref{eq:q-trivalent}.

\Needspace{9\baselineskip}
\begin{lemma}\label{lem:contraction}
Let \(\Gamma'\) be obtained from \(\Gamma\) by contracting an edge \(e\) joining distinct vertices. Under the natural identification of the corresponding solution spaces, the quadratic form is preserved:
\[
q_{\Gamma'}=q_\Gamma.
\]
\end{lemma}
\begin{proof}
Note first that \eqref{eq:q-highvalence} is cyclically invariant, hence well-defined, since
moving \(a_1\) to the end changes the sum by
\[
 -2\omega\Bigl(a_1,\sum_{j=2}^k a_j\Bigr)
 =-2\omega(a_1,-a_1)=0.
\]
We will now show that contracting a non-loop edge, with the local system transported through the contraction, induces an isomorphism on twisted cycle spaces which preserves the vertex-sum form.
To contract an edge joining distinct vertices, trivialise the local system on its contractible neighbourhood. This is achieved via gauge transformations on vertices. Let the two lists of exterior vectors be \(a_1,\ldots,a_p\) and \(b_1,\ldots,b_q\), in the orders induced at the merged vertex. Their sums are \(s\) and \(-s\). The internal values are \(-s\) and \(s\), so the vertex equations determine the internal edge uniquely from the exterior data. This proves the isomorphism on kernels. The old local quadratic form is
\[
 \sum_{i<j}\omega(a_i,a_j)+\sum_{i<j}\omega(b_i,b_j);
\]
the contributions pairing the internal value with the exterior values vanish. At the merged vertex the only additional term is
\[
 \sum_{i,j}\omega(a_i,b_j)=\omega(s,-s)=0.
\]
Thus \(q_\Gamma\) is invariant under edge contraction.
\end{proof}

The following result gives a comparison with the cohomological construction of the intersection pairing.
\begin{proposition}\label{prop:intersection}
Under~\eqref{eq:W}, the bilinear form $Q_\Gamma$ is the twisted intersection pairing $I_\rho$. Equivalently, under~\eqref{eq:PD} it is the relative cup pairing $\mathscr I_\rho$, with coefficient normalisation~\eqref{eq:omega} and the given surface orientation.
\end{proposition}
\begin{proof}
Thicken $\Gamma$ into a polygon inside $S$: Thicken each edge $e$ into a rectangle $r_e$, and each vertex $v$ of degree $k$ into a $k$-gon $D_v$. We glue each side of the $k$-gon $D_v$ with the transverse side of the rectangle $r_e$ for the corresponding half-edge of $e$. The resulting polygon is a deformation retract of the surface $S$. A twisted cycle $\xi$ has a relative Poincar\'e-dual form $\alpha_\xi$ on the polygon constructed as follows. Let $\chi$ be a smooth function on each rectangle varying transversely from \(0\) to \(1\), and constant near the sides parallel to the edge $e$, and the sign is chosen according to the oriented intersection convention. 
On a rectangle, take
\[
 \alpha_\xi=\xi_e\,\dd\chi.
\]
Parallel transport supplies the coefficient along the strip.
\par

On a vertex $k$-gon $D_v$, trivialise \(\V\). If the signed incident values are \(a_1,\ldots,a_k\), the restriction of $\alpha_\xi$ on the rectangles to the $i$-th side of $D_v$ equals $a_id\chi$. 
Define
\[
 s_0=0,\qquad s_i=\sum_{j=1}^i a_j,\qquad s_k=0.
\]
Since $s_k= 0$, we can define a function $f$ on the boundary $\partial D_v$ by $f = s_{i-1} + a_i\chi$ on the $i$-th side. 
We extend $f$ over the $k$-gon $D_v$ smoothly. Additive constants in the local linear parts of $f$ do not affect their differentials. The resulting forms $\alpha_\xi$ and $df$ glue along each side of the $k$-gons, are closed, and vanish near the surface boundary. Their transverse integrals are the edge coefficients, so they represent the dual class in~\eqref{eq:PD}.\par

The strip contribution to \(\omega(\alpha_\xi\wedge\alpha_\xi)\) is zero. Stokes' theorem on a vertex disk gives
\begin{align*}
 \int_{D_v}\omega(\dd f\wedge\dd f)
 &=\int_{\partial D_v}\omega(f,\dd f)\\
 &=\sum_{i=1}^k\int^1_0\omega(s_{i-1}+a_i\chi(t),a_i\chi'(t))dt =\sum_{i=1}^k\omega(s_{i-1},a_i)
 =\sum_{j<i}\omega(a_j,a_i).
\end{align*}
In the third equality the term involving \(\omega(a_i,a_i)\) vanishes. This is exactly~\eqref{eq:q-highvalence}. Summing over disks proves equality of the quadratic forms and hence also for the associated bilinear forms which proves the proposition.
\end{proof}

\begin{corollary}\label{cor:graph-metric}
Under the boundary assumptions of Theorem~\ref{thm:main},
\[
 \ker Q_\Gamma=V_\partial^\Gamma,\qquad
 W_\Gamma/V_\partial^\Gamma\cong H_1(S;\V)/V_\partial,
\]
and the induced form is the positive metric $Q_\rho$.
When there are no Ramond cusps, $V_\partial^\Gamma=0$ and $Q_\Gamma$ itself
is positive definite.
\end{corollary}
\begin{proof}
Apply Proposition~\ref{prop:intersection},
Lemma~\ref{prop:kernel}, and Theorem~\ref{thm:main}.
\end{proof}

We henceforth also write $V_\partial$ for its image in a graph model.
The kernel identification is global: cancellation of a peripheral
cycle's mixed vertex terms follows from the boundary exact sequence,
not from vanishing of each individual vertex contribution.

\subsection{Dimer presentation and Whitehead moves}\label{sec:dimers}

Let $D\subset E(\Gamma)$ be a dimer consisting of non-loop edges, with each vertex incident with exactly one matching half-edge. In a trivalent spine,
\[
 |V(\Gamma)|=2(2g-2+n),\quad
 |E(\Gamma)|=3(2g-2+n),\quad
 |D|=2g-2+n.
\]
The complementary graph \(D^c\) is a union of circles. Order the chain coordinates as matching and complementary edges and write
\begin{equation}\label{eq:boundary-blocks}
 C_1(\Gamma;\V)=(\R^2)^D\oplus(\R^2)^{D^c},
 \qquad \partial_\rho=(A_D\ A_{D^c}).
\end{equation}
The second block $A_{D^c}$ is square.
The property of admissibility of a dimer, given in the introduction,  is equivalent to the following conditions. 
\begin{proposition}\label{prop:dimer}
Let $D\subset\Gamma$ be a dimer.  The following conditions are equivalent:
\begin{enumerate}
\item \(A_{D^c}\) is invertible; 
\item every complementary circle \(C\subset D^c\) has holonomy \(T_C\) with no eigenvalue \(1\);
\item every cuspidal Ramond boundary circle contains a dimer edge;
\item projection to the dimer-edge values is an isomorphism
\[
W_\Gamma\longrightarrow(\R^2)^D.
\]
\end{enumerate}
When these conditions hold, the inverse projection is
\begin{equation}\label{eq:Phi}
\Phi_{\Gamma,D}(u)
=
\begin{pmatrix}
u\\
-A_{D^c}^{-1}A_Du
\end{pmatrix}.
\end{equation}
In compatible symplectic frames,
\begin{equation}\label{eq:dimer-det}
\det A_{D^c}
=
\pm\prod_{C\subset D^c}\det(I-T_C)
=
\pm\prod_{C\subset D^c}(2-\tr T_C).
\end{equation}
\end{proposition}

\begin{proof}
Each vertex has two complementary half-edges, so the complementary equations $A_{D^c}u=0$ split into cyclic blocks. On one such circle $C$, successive vertex equations determine every edge value from one initial value $x$ and the dimer-edge values. After one circuit the remaining equation is
\[
(I-T_C)x=s_C(u),
\]
where \(s_C\) is linear in the dimer-edge values incident to that circle. The homogeneous block is invertible exactly when \(I-T_C\) is invertible. Eliminating the successive edge variables uses determinant one edge parallel transports and leaves \(I-T_C\) as the sole remaining block.  Permutations and orientation conventions account for the possible overall sign in~\eqref{eq:dimer-det}. This proves the equivalence of (1) and (2), and the determinant formula. The  equivalence of (2) and (3) is due to the fact that if a complementary circle \(C\subset D^c\) has holonomy with eigenvalue \(1\) then it is necessarily parabolic with positive trace hence a Ramond cusp. If (1) holds, solving~\eqref{eq:boundary-blocks} gives~\eqref{eq:Phi}, hence (4). Conversely, a nonzero vector in \(\ker A_{D^c}\) is a twisted cycle with zero dimer-edge values, contradicting (4).
\end{proof}
When there are no Ramond cusps, each complementary circle is simple and essential because $\Gamma$ is a spine. Its holonomy is hyperbolic, or it is peripheral with negative-parabolic holonomy. Thus every chosen dimer is admissible. With Ramond cusps, a complementary circle parallel to a Ramond cusp makes $A_{D^c}$ singular.

The coordinate matrix of the pairing is given as follows.  
For a trivalent vertex, let \(S_{v,i}:C_1(\Gamma;\V)\to\R^2\) extract its \(i\)-th signed half-edge value. Define the symmetric ambient matrix
\[
M_\Gamma(u,u') = \frac12\sum_v\left[\omega(S_{v,1}(u), S_{v,2}(u'))
+ \omega(S_{v,1}(u'), S_{v,2}(u))\right].
\]
Its restriction to \(W_\Gamma\) is \(Q_\Gamma\). The matrix with respect to the dimer decomposition is therefore
\begin{equation}\label{eq:QD}
 Q_{\Gamma,D}=\Phi_{\Gamma,D}^tM_\Gamma\Phi_{\Gamma,D}.
\end{equation}
This formula computes every diagonal and mixed block.

Now consider Ramond cusps.  Let $D$ be an admissible dimer.  The image of $V_\partial$ inside the local trivialisation defined by $D$ defines $\mathcal V_\partial\subset(\R^2)^D$ so that
\begin{equation}\label{eq:dimer-kernel}
 \ker Q_{\Gamma,D}=\mathcal V_\partial,\qquad
(\R^2)^D/\mathcal V_\partial\cong W_\Gamma/V_\partial.
\end{equation}
These follow by pulling back Corollary~\ref{cor:graph-metric}
through $\Phi_{\Gamma,D}$. In particular, the full dimer matrix
is positive semidefinite, and becomes positive definite on the
quotient. It is already positive definite when there are no Ramond cusps.

For an explicit matrix of the quotient metric, choose a local
frame represented by a matrix $S_D$ of size $(4g-4+2n)\times N$, where
$N=4g-4+2n-r$ and the columns of $S_D$ project to a basis of
$(\R^2)^D/\mathcal V_\partial$. Then
\begin{equation}\label{eq:reduced-Gram}
 \overline G_D=S_D^tQ_{\Gamma,D}S_D>0.
\end{equation}

\subsection{Whitehead comparison of graph models}\label{sec:flips}
Let \(E\) join two distinct vertices of \(\Gamma\). Contracting it gives a four-valent fatgraph \(\Gamma_0\).   The other expansion produces \(\Gamma'\) with new edge \(E'\). Thus
\[
 \Gamma\xrightarrow{c}\Gamma_0\xleftarrow{c'}\Gamma'.
\]
All three graphs carry the restriction of the same flat bundle on the same marked surface. Lemma~\ref{lem:contraction} supplies isomorphisms
\[
 c_*:W_\Gamma\xrightarrow{\sim}W_{\Gamma_0},\qquad
 c'_*:W_{\Gamma'}\xrightarrow{\sim}W_{\Gamma_0}.
\]
Define
\begin{equation}\label{eq:graph-flip}
 \Psi_{\Gamma,\Gamma'}=(c'_*)^{-1}c_*:
 W_\Gamma\to W_{\Gamma'}.
\end{equation}
This is the comparison between the two graph kernels induced by contraction and expansion inside the marked surface.

\begin{figure}[!htbp]
\centering
\begin{tikzpicture}[scale=.9,line cap=round,>=Stealth]
\begin{scope}
 \coordinate (p) at (-.48,0); \coordinate (q) at (.48,0);
 \draw (p)--(-1.2,1) node[above] {$a$};
 \draw (p)--(-1.2,-1) node[below] {$b$};
 \draw (q)--(1.2,-1) node[below] {$c$};
 \draw (q)--(1.2,1) node[above] {$d$};
 \draw[very thick,->] (p)--node[above] {$e$}(q);
 \fill (p) circle(1.6pt); \fill (q) circle(1.6pt);
 \node at (0,-1.55) {$\Gamma$};
\end{scope}
\draw[->] (1.6,0)--node[above] {$c$}(2.3,0);
\begin{scope}[xshift=3.5cm]
 \draw (-.8,1)--(0,0)--(-.8,-1);
 \draw (.8,-1)--(0,0)--(.8,1);
 \node[above] at (-.8,1) {$a$}; \node[below] at (-.8,-1) {$b$};
 \node[below] at (.8,-1) {$c$}; \node[above] at (.8,1) {$d$};
 \fill (0,0) circle(1.8pt);
 \node at (0,-1.55) {$\Gamma_0$};
\end{scope}
\draw[<-] (4.7,0)--node[above] {$c'$}(5.4,0);
\begin{scope}[xshift=7cm]
 \coordinate (r) at (0,-.42); \coordinate (s) at (0,.42);
 \draw (s)--(-1.2,1) node[above] {$a$};
 \draw (r)--(-1.2,-1) node[below] {$b$};
 \draw (r)--(1.2,-1) node[below] {$c$};
 \draw (s)--(1.2,1) node[above] {$d$};
 \draw[very thick,->] (r)--node[right] {$e'$}(s);
 \fill (r) circle(1.6pt); \fill (s) circle(1.6pt);
 \node at (0,-1.55) {$\Gamma'$};
\end{scope}
\end{tikzpicture}
\caption{The common four-valent contraction. The exterior labels are signed values in one flat frame, in cyclic order \(a,b,c,d\).}
\label{fig:flip}
\end{figure}
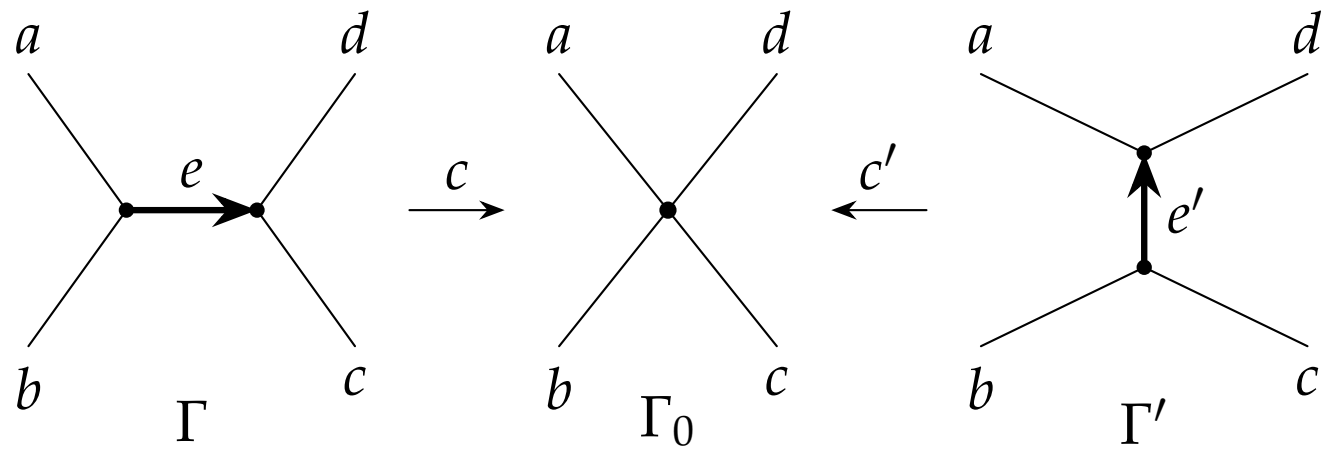

\subsection{The local four-vector identity}
\Needspace{11\baselineskip}
\begin{theorem}\label{thm:flip}
The map~\eqref{eq:graph-flip} preserves the pairing:
\begin{equation}\label{eq:flip-isometry}
 Q_{\Gamma'}(\Psi_{\Gamma,\Gamma'}\xi,
             \Psi_{\Gamma,\Gamma'}\eta)
 =Q_\Gamma(\xi,\eta)
 \quad\text{for every }\xi,\eta\in W_\Gamma.
\end{equation}
The statement does not require a dimer or nondegeneracy of \(Q\).
\end{theorem}
\begin{proof}
Choose a flat frame on the contractible flip neighbourhood. Let \(a,b,c,d\) be the exterior signed values of a solution in cyclic order, so
\[
 a+b+c+d=0.
\]
Before the flip the vertex equations are
\[
 a+b-e=0,\qquad c+d+e=0,
\]
and after it they are
\[
 b+c-e'=0,\qquad d+a+e'=0.
\]
Thus the exterior solution is unchanged and the internal values are
\(e=a+b\) and \(e'=b+c\). The two old vertex contributions sum to
\(\omega(a,b)+\omega(c,d)\); the two new ones sum to
\(\omega(b,c)+\omega(d,a)\). Since \(d=-a-b-c\),
\[
 \omega(a,b)+\omega(c,d)
 =\omega(a,b)+\omega(a,c)+\omega(b,c)
 =\omega(b,c)+\omega(d,a).
\]
Every exterior vertex contribution is unchanged. Hence the quadratic forms agree on \emph{all} solutions, so this also holds for the associated bilinear forms yielding \eqref{eq:flip-isometry}. The argument is also the four-valent instance of Lemma~\ref{lem:contraction}.
\end{proof}

The exterior half-edges may be connected to each other outside the flip neighbourhood. The proof therefore includes theta-graph configurations. Since the comparison is induced on surface homology, it also preserves the boundary-cycle subspace \(V_\partial\) and descends to an isometry of the Ramond quotients.

Choose any admissible matchings $D$ and $D'$ respectively on the graphs $\Gamma$ and $\Gamma'$. The full coordinate transition is
\begin{equation}\label{eq:Fcoords}
 F=\Phi_{\Gamma',D'}^{-1}\Psi_{\Gamma,\Gamma'}\Phi_{\Gamma,D}.
\end{equation}
It makes the diagram
\[
\begin{array}{ccc}
 (\R^2)^D &\xrightarrow{\ F\ }&(\R^2)^{D'}\\[1mm]
 {\scriptstyle\Phi_{\Gamma,D}}\downarrow&&
 \downarrow{\scriptstyle\Phi_{\Gamma',D'}}\\[1mm]
 W_\Gamma&\xrightarrow{\ \Psi_{\Gamma,\Gamma'}\ }&W_{\Gamma'}
\end{array}
\]
commute.

\begin{corollary}\label{cor:congruence}  
For the matrices in~\eqref{eq:QD} and~\eqref{eq:Fcoords},
\begin{equation}\label{eq:full-congruence}
 F^tQ_{\Gamma',D'}F=Q_{\Gamma,D}.
\end{equation}
The induced map on quotients is an isometry for $Q$.
\end{corollary}
\begin{proof}
Substitute~\eqref{eq:Fcoords} into the pullback definitions of the two coordinate forms and use Theorem~\ref{thm:flip}. Explicitly,
\[
 F^*\Phi_{\Gamma',D'}^*Q_{\Gamma'}
 =\Phi_{\Gamma,D}^*\Psi_{\Gamma,\Gamma'}^*Q_{\Gamma'}
 =\Phi_{\Gamma,D}^*Q_\Gamma.
\]
\end{proof}
The calculation in \ref{thedum}, proved at the graph level, gives an explicit example
of the transformation of the metric under transition functions given by \eqref{eq:full-congruence}.

Now suppose $E\in D$ and $D'=(D\setminus\{E\})\cup\{E'\}$. Choose compatible frames on the common matching edges and write coordinates as $(u,z)$, where $z\in\R^2$ belongs to $E$. The exterior values are unchanged, so
\[
 \binom{u'}{z'}=
 \begin{pmatrix}I&0\\B&A\end{pmatrix}\binom uz,
 \qquad z'=Bu+Az.
\]
The block \(B\) is not generally zero. A calculation with \(u=0\) determines only \(A\). For a common edge \(E_i\), a solution in \(V_{E_i}(\Gamma,D)\) can acquire \(z'=B_i u_i\), hence its image need not be \(V_{E_i}(\Gamma',D')\).

This dependence of the solution subspaces is not an obstruction to invariance. It is exactly the information retained by \(B\) and by the mixed blocks of \(Q_{\Gamma,D}\). A proof confined to the \(2\)-dimensional flipped-edge subspace cannot establish~\eqref{eq:full-congruence} for the full bundle.

For quotient frames as in~\eqref{eq:reduced-Gram}, define
$\overline F$ by requiring that every column of
\[
 FS_D-S_{D'}\overline F
\]
lie in $\ker Q_{\Gamma',D'}$. Since $Q_{\Gamma',D'}$ vanishes on this
kernel, all terms involving that difference vanish, and
\begin{equation}\label{eq:reduced-congruence}
 \overline F^{\,t}\overline G_{D'}\overline F
 =S_D^tF^tQ_{\Gamma',D'}FS_D
 =\overline G_D.
\end{equation}
This proves the matrix identity for the positive Ramond quotient
without choosing a canonical complement to its boundary cycles.

\subsection{An explicit procedure for computing the full transition}
Let \(P_{D'}\) denote projection to the new matching-edge values. Since \(\Phi_{\Gamma',D'}^{-1}=P_{D'}\) on the solution space,
\begin{equation}\label{eq:full-algorithm}
 F=P_{D'}\Psi_{\Gamma,\Gamma'}
       \begin{pmatrix}I\\-A_{D^c}^{-1}A_D\end{pmatrix}.
\end{equation}
Thus one may compute its columns by assigning a coordinate vector on the old matching, solving the complementary-circle equations, preserving the four exterior values across the flip, setting \(e'=b+c\), and reading off the new matching values. In the matched-edge case, this gives both $A$ and $B$. In a fixed graph gauge the entries are rational functions of edge parallel transports on the admissible locus. The graph-level proof shows that the resulting matrix must satisfy~\eqref{eq:full-congruence}; the latter is then also a useful check on an implementation.

For a change of dimer on a \emph{fixed} graph, the analogous formula is simply
\[
 F=\Phi_{\Gamma,D'}^{-1}\Phi_{\Gamma,D}.
\]

Whitehead moves express the intrinsic naturality of
Proposition~\ref{prop:naturality} in explicit graph coordinates. 
A fixed marked spine and an admissible dimer give a solution
trivialisation over the marked Fuchsian parameter space, after choosing
compatible coefficient frames. A change of marking generally changes
that spine.  For the Ptolemy groupoid and its presentation by Whitehead
moves, see \cite{PenDec} and \cite[Section~2]{BKPCan} for a detailed treatment for surfaces
with one boundary component.  The spin and super-Ptolemy framework is described in~\cite{PZeDec}.
These comparisons are useful even when one fixed graph suffices to
parametrise the marked family.

\begin{proposition}\label{prop:coherence}
For a fixed marked flat bundle, the graph comparison maps induced by flips compose according to the underlying identifications of surface homology. In particular, involutivity, disjoint-flip commutativity, and the pentagon relation hold on twisted cycle spaces after the prescribed endpoint identifications of frames and markings. Their matrices in any admissible dimer presentation satisfy the corresponding identities.
\end{proposition}
\begin{proof}
Every contraction or expansion in a flip is a homotopy equivalence of marked spines inside the same surface, with the same local system. Its map on \(H_1\) is therefore the one induced by that marked homotopy equivalence. A sequence of flips representing a relation induces the identity identification of $H_1(S;\V)$. Since a graph has no two-chains, the composite is already the identity on its cycle space. It preserves the boundary-cycle subspace and induces the same identity on the quotient. Conjugating by the endpoint coordinate maps proves the matrix statement. Any endpoint gauge change must be included before comparing the matrices.
\end{proof}

\subsection{Mapping-class matrices}
Let $f$ be an orientation-preserving diffeomorphism with a specified
spin lift. On the intrinsic bundle its action is the one supplied by
naturality. A sequence of flips comparing $f\Gamma$ with $\Gamma$
expresses that same action in a fixed graph trivialisation. If $x$ is
a marked Fuchsian point, $G(x)$ the full or quotient Gram matrix,
and $M_f(x)$ the corresponding complete coordinate matrix, then
\begin{equation}\label{eq:MCG-matrix}
 M_f(x)^tG(fx)M_f(x)=G(x).
\end{equation}
At the graph level this reads
\[
 Q_{f\Gamma}(f_*\xi,f_*\eta)=Q_\Gamma(\xi,\eta).
\]
The entries of $M_f$ depend on the marked structure. They satisfy the
corresponding cocycle identities, with the endpoint frame and spin
identifications included. In particular, they are not in general
constant matrices preserving one fixed Euclidean form.

The central spin automorphism acts by $-I$ on the cohomology fibres,
and is an isometry. Tracking it is necessary for the orbifold bundle
and for volume weights, even though it has no effect on the coarse
point of Teichm\"uller space.

\begin{proof}[Proof of Theorem~\ref{thm:graph-main}]
Proposition~\ref{prop:intersection} and
Corollary~\ref{cor:graph-metric} prove the vertex formula and its
kernel statement. Proposition~\ref{prop:dimer} constructs the
matching coordinates.  Equations~\eqref{eq:dimer-kernel}
and~\eqref{eq:reduced-Gram} identify their quotient metric.
Theorem~\ref{thm:flip} and Corollary~\ref{cor:congruence} give
the full flip isometry, and~\eqref{eq:reduced-congruence} gives
the quotient congruence. Proposition~\ref{prop:coherence}
establishes compatibility with the flip relations, while
\eqref{eq:MCG-matrix} expresses changes of marking.
\end{proof}

\subsection{Orthogonal frames and the metric density}
On the reduced space, let $G>0$ and suppose that a change of coordinates
$u'=Fu$ satisfies $G=F^tG'F$. The normalised coordinates
$x=G^{1/2}u$ then satisfy
\[
 x'=Ox,\qquad
 O=(G')^{1/2}FG^{-1/2},\qquad O^tO=I.
\]
Thus normalised frames have orthogonal transition matrices. 
Taking determinants gives
\[
 \det G=(\det F)^2\det G'.
\]
Hence the metric defines the coordinate-independent density
\begin{equation}\label{eq:density}
 \sqrt{\det G}\,|\dd u_1\cdots\dd u_N|
\end{equation}
in the cohomology fibres. Its role in constructing a measure on
moduli is discussed in the next section.

There is an intrinsic orthogonality statement.

\begin{proposition}\label{prop:pants-split}
Cut \(S\) along disjoint essential interior circles and let \(P_1,\ldots,P_k\) be the resulting pieces.
Then inclusion induces an orthogonal decomposition
\[
 \bigl(H_1(S;\V),Q\bigr)
 \cong
 \mathop{\perp}_{i=1}^k
 \bigl(H_1(P_i;\V),Q_{P_i}\bigr).
\]
\end{proposition}
\begin{proof}
Let $A$ be the union of the disjoint interior circles, $N$ a closed tubular neighborhood of $A$, and $N^\circ$ its interior.  Then
\begin{equation}  \label{cohdec}
 H^*(S,\partial S;\V)
 \cong H^*(S,\partial S\cup N;\V)
 \cong \bigoplus_{i=1}^k H^*(P_i,\partial P_i;\V),
\end{equation}
where the first isomorphism uses the exact sequence of the triple
$(S,\partial S\cup N,\partial S)$ and acyclicity of $N$, the second isomorphism uses excision and $S\setminus N^\circ=\coprod_{i=1}^k P_i$.

Since $(S\setminus {P_j}^\circ) \cup (S\setminus {P_k}^\circ) = S$ if $j\neq k$ the decomposition \eqref{cohdec} is orthogonal with respect to the cup product, or equivalently $Q$.  By Poincare-Lefschetz duality applied to $H^1$ we have
\[
 \bigl(H_1(S;\V),Q\bigr)
 \cong
 \mathop{\perp}_{i=1}^k
 \bigl(H_1(P_i;\V),Q_{P_i}\bigr).
\]


\end{proof}

Every positive-length geodesic cutting circle is acyclic for either spin sign. A pants decomposition along such circles therefore gives an orthogonal decomposition into two-dimensional twisted homology pieces. If a piece has $r_i$ Ramond cusps, its quotient by those boundary cycles has dimension $2-r_i$, and the decomposition descends to the corresponding quotient spaces. 

\begin{example}
Embed \(K_4\) as a planar fatgraph spine of a four-holed sphere.
\begin{figure}[ht]
\centering
\begin{tikzpicture}[scale=1.25,
  vertex/.style={circle,fill=black,inner sep=1.6pt},
  cycle/.style={thick},
matching/.style={line width=2pt}
]

\coordinate (v1) at (90:1.8);
\coordinate (v2) at (210:1.8);
\coordinate (v3) at (330:1.8);
\coordinate (o)  at (0,0);

\draw[cycle] (v1) arc[start angle=90,end angle=210,radius=1.8];
\draw[cycle] (v2) -- (o) -- (v3);
\draw[cycle] (v3) arc[start angle=330,end angle=450,radius=1.8];

\draw[matching] (o) -- (v1);
\node[right] at (0.12,0.90) {$E_1$};

\draw[matching] (v2) arc[start angle=210,end angle=330,radius=1.8];
\node[below] at (0,-1.92) {$E_2$};

\node[vertex] at (v1) {};
\node[vertex] at (v2) {};
\node[vertex] at (v3) {};
\node[vertex] at (o) {};

\node[left] at (-1.8,0.55) {$C$};

\end{tikzpicture}
\caption{The planar $K_4$ fatgraph.  The four-cycle $C$ separates
the two dimer edges $E_1$ and $E_2$.}
\label{fig:planar-K4}
\end{figure}
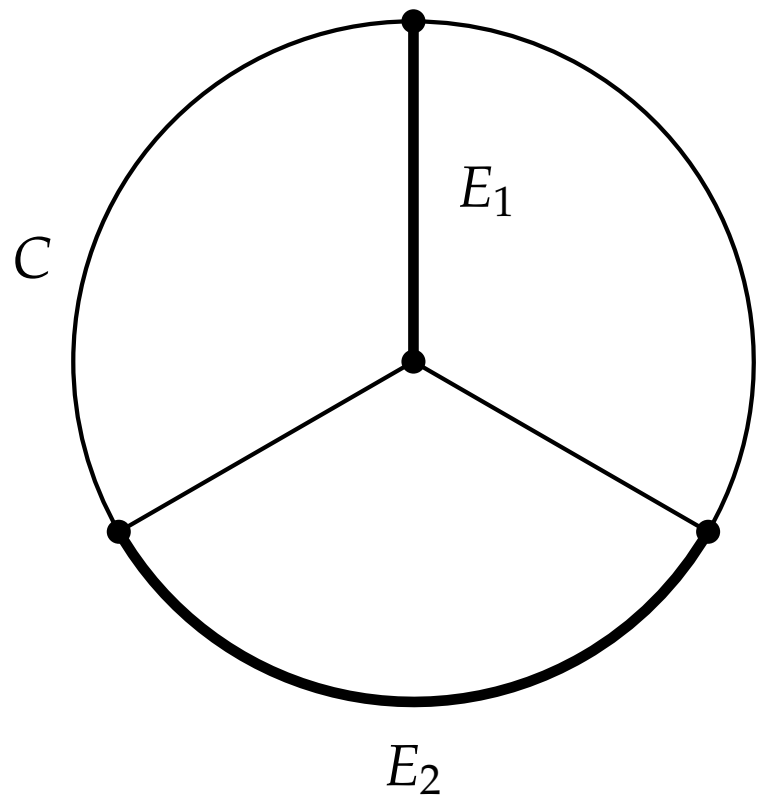
Choose a four-cycle \(C\), and take as the dimer the remaining two edges, one on each side of \(C\). If \(I-T_C\) is invertible, the two dimer subspaces are orthogonal. Indeed, the solution with only the first dimer edge value nonzero is supported on \(C\) and the first chord, and similarly for the second. Push the shared cycle $C$ slightly into the corresponding side before thickening each support. The resulting subgraphs are spines of the two pants pieces, and acyclicity of $C$ makes each solution uniquely determined by its chord value. Thus the dimer subspaces are precisely the two pants summands. Proposition~\ref{prop:pants-split} therefore proves their orthogonality.
The graph has four vertices and six edges.  The orthogonality uses its planar cyclic orders and the position of the two chords.
\end{example}

\section{The super-volume problem}\label{sec:super}

\subsection{Torsion and the odd directions}
Stanford--Witten construct the super-volume measure from torsion
for flat $\OSp(1|2)$ connections and integrate the resulting
Berezinian~\cite[Section~3]{SWiJTG}. This does not require a preferred
connection on a bundle over reduced moduli. Their Euler-class
comparison is a separate description~\cite[Appendix~A]{SWiJTG}.

At a reduced flat connection, the even and odd coefficient
representations are $\mathfrak{sl}_2$ and $\R^2$, respectively.
The corresponding standard-coefficient cohomology describes the
odd infinitesimal directions. To keep tangent and cotangent
conventions separate, write $F$ for the odd tangent bundle of a
supermanifold $\widehat M$ with reduced space $M$. Then
\[
 \Ber(T^*\widehat M)|_M\cong\det T^*M\otimes\det F.
\]
In the holomorphic cusp description, the spaces $H^0\bigl(C,K_C\otimes L(D_{\NS})\bigr)$
 describe odd \emph{cotangent} directions,
dual to the spin cohomology groups by Serre duality. 

A Berezinian is not an ordinary exterior top form on the odd
bundle. Its integral depends on the full even and odd coordinate
changes. In particular, quadratic corrections to even coordinates
can contribute through the integration domain even when the local
density has zero top odd coefficient~\cite[Section~3.5.5]{SWiJTG}.
The metric and the linear dimer transitions provide
part of this data, but do not alone determine the super-volume.  A description of the natural connection intrinsic to the character variety is also needed.  This is related to understanding the complex structure on $E_{g,\sigma}(\mathbf L)$ induced by the period map. This question was studied for the local $\mathfrak{sl}(2,\R)$-system in \cite{SaiGen}.


\subsection{Open questions}
\begin{problem}
Compute the full dimer transition matrices in useful shear or
Penner gauges, and compare them with the linear odd part of the
super-Ptolemy transformations in~\cite{PZeDec}, including the mixed
blocks and spin signs.
\end{problem}
\begin{problem}
Find a characterisation of the natural connection $\nabla$ on $E_{g,\sigma}(\mathbf L) \to \M^{\mathrm{spin}}_{g,\sigma}(\mathbf L)$  intrinsic to the character variety.
\end{problem}
\begin{problem}
Prove that the super volume vanishes when there are Ramond boundary geodesics.
\end{problem}

\appendix
\Needspace{10\baselineskip}
\section{Local matrix calculations}\label{app:local}

In this appendix we prove  positive definiteness of the metric, and its transitions, using the fatgraph model in simple examples.  

\subsection{A trace-zero identity}

Locally
\[
 \omega(u,v)=u_1v_2-u_2v_1=u^tJ_0v,
 \qquad J_0=\begin{pmatrix}0&1\\-1&0\end{pmatrix}.
\]

\begin{lemma}\label{lem:tracezero}
For any \(2\times2\) matrix \(A\),
\[
 A^tJ_0+J_0A=(\tr A)J_0,
 \qquad
 \Sym(J_0A)=J_0\left(A-\frac{\tr A}{2}I\right).
\]
In particular, \(J_0A\) is symmetric if and only if \(\tr A=0\). If \(g\in\SL(2,\R)\) and \(g-I\) is invertible, then
\[
 \tr(g-I)^{-1}=-1.
\]
\end{lemma}
\begin{proof}
The first two identities follow by directly checking on a general \(2\times2\) matrix.   For the last identity, Cayley--Hamilton gives
\[
 (g-I)^{-1}=\frac{(\tr g-1)I-g}{2-\tr g},
\]
and the right hand side has trace \(-1\).
\end{proof}

\subsection{Theta graph: planar and torus fatgraph structures}
We give two direct calculations showing positivity of the intersection form $Q_\rho$ on $E_{g,\sigma}(\mathbf L) \to \M^{\mathrm{spin}}_{g,\sigma}(\mathbf L)$ realised by a $2\times 2$ matrix on a local chart for the bundle  for $(g,n)=(0,3)$ then $(g,n)=(1,1)$.

Let $\Gamma$ be a trivalent fatgraph with two vertices homeomorphic to the graph shown below.  There are two such fatgraph types---the planar graph shown below, and the genus 1 graph which we deal with later.  For both types, orient all three edges from one vertex to the other, with edge parallel transports \(I,g,h\) and source values \(u,x,y\). The cycle condition \eqref{eq:cocycle} produces the equations
\[
 u+x+y=0,\qquad u+gx+hy=0.
\]
Since \(gh^{-1}\) is hyperbolic---it corresponds to a geodesic for the torus type and a boundary component for the planar type which we assume is not a Ramond cusp hence it has no eigenvalue \(1\). Thus
$g-h=(gh^{-1}-I)h$ is invertible.

Thus \(g-h=(gh^{-1}-I)h\) is invertible, and the cycle equations give 
\[
 x=B u,\qquad y=-(g-h)^{-1}(g-I)u,
 \qquad B=(g-h)^{-1}(h-I).
\]
The signs below correspond to the explicitly stated cyclic orders---reversing the whole surface orientation changes the sign of the form, but not its determinant.

For the \emph{planar} type, choose cyclic orders
\[
 (-x,-u,-y),\qquad(gx,hy,u).
\]
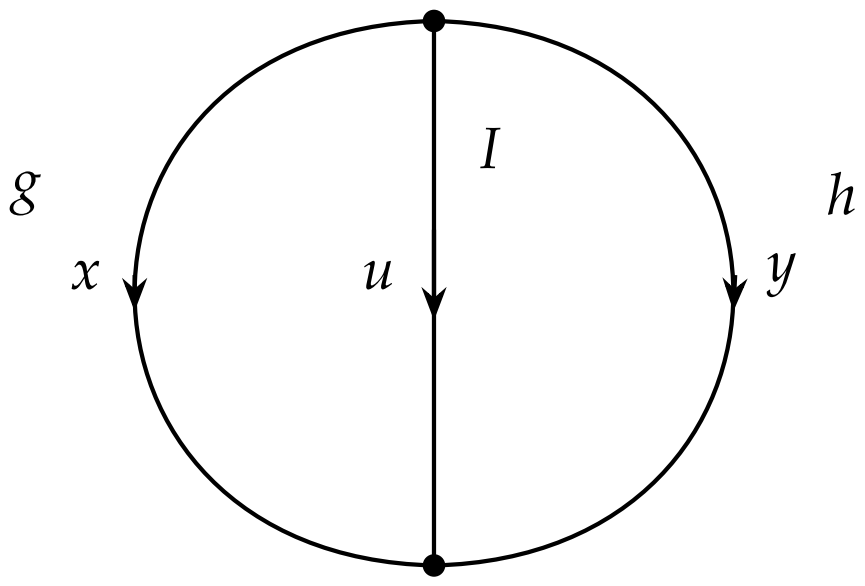
\begin{center}
\begin{tikzpicture}[scale=1.2,
  edge/.style={line width=.8pt},
  vertex/.style={circle,fill=black,inner sep=1.5pt},
  arr/.style={-{Stealth[length=2.2mm]},line width=.8pt}
]

\coordinate (top) at (0,1.5);
\coordinate (bot) at (0,-1.5);

\draw[edge] (top)
  .. controls (-2.2,1.45) and (-2.2,-1.45) .. (bot);
\draw[edge] (top) -- (bot);
\draw[edge] (top)
  .. controls (2.2,1.45) and (2.2,-1.45) .. (bot);

\draw[arr] (-1.65,.1) -- (-1.65,-.1);
\draw[arr] (0,.35) -- (0,-.15);
\draw[arr] (1.66,.1) -- (1.65,-.1);

\node[vertex] at (top) {};
\node[vertex] at (bot) {};

\node[left]  at (-1.72,.10) {$x$};
\node[left]  at (-.10,.10) {$u$};
\node[right] at (1.72,.10) {$y$};

\node[left]  at (-2.05,.55) {$g$};
\node[right] at (.12,.80) {$I$};
\node[right] at (2.05,.55) {$h$};

\end{tikzpicture}
\end{center}

The vertex sum from \eqref{eq:q-trivalent} is
\[
 q_\Gamma(u)=\omega(x,u)+\omega(u,gx)
        =\omega(u,(g-I)Bu).
\]
Thus
\[
 Q_\Gamma=J_0(g-I)(g-h)^{-1}(h-I).
\]
This matrix is symmetric. To see this, first assume \(g-I\), \(h-I\), and \(g-h\) are invertible, and put
\begin{equation}  \label{eq:planar-T}
 T=(g-I)^{-1}-(h-I)^{-1}.  
\end{equation}
Its inverse is
\[
 T^{-1}=(I-g)(g-h)^{-1}(h-I),
\]
so by Lemma~\ref{lem:tracezero}, $\tr T=0$ hence $\tr T^{-1}=0$, and apply Lemma~\ref{lem:tracezero} once more to conclude that $Q_\Gamma$ is symmetric.  Symmetry of $Q_\Gamma$ now follows generally by continuity on the locus where \(g-h\) is invertible.

Put
\[
 X=\tr g,\quad Y=\tr h,\quad Z=\tr(gh^{-1}),\quad\Delta=2-Z.
\]
Since \(\det(g-h)=\Delta\),
\[
 \det Q_\Gamma=\frac{(2-X)(2-Y)}{2-Z}.
\]
For geometric pants with acyclic boundary components, the number of positive-trace boundary lifts is even. Indeed, the three boundary classes have sum zero and pairwise zero intersection in mod-two homology.  The spin quadratic refinement therefore takes the value \(1\), equivalently the Ramond or positive-trace sign, an even number of times~\cite{PZeDec}. The three factors \(2-X,2-Y,2-Z\) therefore have positive product, proving \(\det Q_\Gamma>0\). 

It remains to calculate $\tr Q_\Gamma$.  By nondegeneracy and connectedness of Teichm\"uller space of hyperbolic structures with variable
boundary lengths,
it suffices to check positivity at one point in each spin component.
Every pair of pants has an NS end, which we label first. Take
\[
 g=-\begin{pmatrix}1&-1\\0&1\end{pmatrix},
 \qquad
 h=\delta\begin{pmatrix}1/2&0\\-5&2\end{pmatrix},
 \qquad \delta\in\{\pm1\}.
\]
The parabolic $g$ fixes $\infty$ and translates to the left.
The attracting and repelling fixed points of $h^{-1}$ are $3/10$
and $0$, respectively, giving the cuff orientation of the planar
marking above. The disjoint isometric circles of $h^{\pm1}$ lie
in a single fundamental strip for $g$. Pairing these circles
and the sides of the strip gives a pair of pants.

Since $\tr h=\tr(gh^{-1})=5\delta/2$, both remaining cuffs are
geodesic and the determinant formula gives $\det Q_\Gamma=4$.

Since $Q_\Gamma$ is symmetric, Lemma~\ref{lem:tracezero} gives $Q_\Gamma=(\det Q_\Gamma)J_0T$. Therefore $\tr Q_\Gamma=(\det Q_\Gamma)\tr(J_0T)$ so
 \[
  \tr Q_\Gamma=(\det Q_\Gamma)\tr(J_0T)=4(T_{21}-T_{12})
 =1+\frac{20}{5/2-2\delta}>0.
\]
This proves positivity for both spin choices at the base point.
Opening the Neveu--Schwarz cusp preserves positivity by continuity, and
nondegeneracy extends it throughout each fixed-spin component of the Fuchsian locus.

For the \emph{once-holed torus} type, choose cyclic orders
\[
 (-x,-u,-y),\qquad(gx,u,hy).
\]
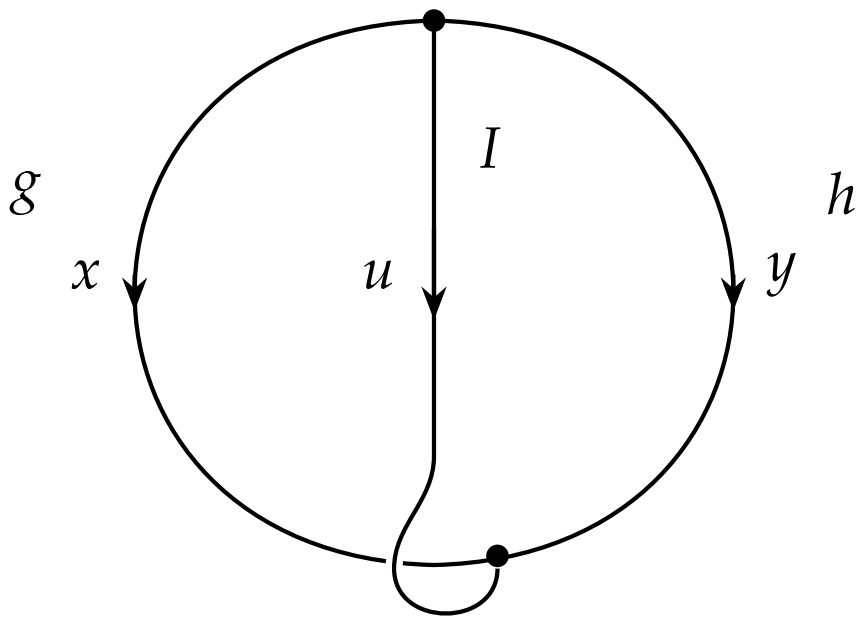
\begin{center}
\begin{tikzpicture}[scale=1.2,
  edge/.style={line width=.8pt},
  vertex/.style={circle,fill=black,inner sep=1.5pt},
  arr/.style={-{Stealth[length=2.2mm]},line width=.8pt},
  under/.style={
    line width=.8pt,
    preaction={draw=white,line width=3.2pt}
  }
]

\coordinate (top) at (0,1.5);
\coordinate (bot) at (0,-1.5);

\draw[edge] (top)
  .. controls (-2.2,1.45) and (-2.2,-1.45) .. (bot);

\draw[edge] (top)
  .. controls (2.2,1.45) and (2.2,-1.45) .. (bot);

\draw[under]
  (top) -- (0,-.90)
  .. controls (0,-1.15) and (-.22,-1.28) .. (-.22,-1.52)
  .. controls (-.22,-1.85) and (.35,-1.85) .. (.35,-1.52);

\draw[arr] (-1.65,.1) -- (-1.65,-.1);
\draw[arr] (0,.35) -- (0,-.15);
\draw[arr] (1.65,.1) -- (1.65,-.1);

\node[vertex] at (top) {};
\node[vertex] at (.35,-1.45) {};

\node[left]  at (-1.72,.10) {$x$};
\node[left]  at (-.10,.10) {$u$};
\node[right] at (1.72,.10) {$y$};

\node[left]  at (-2.05,.55) {$g$};
\node[right] at (.12,.80) {$I$};
\node[right] at (2.05,.55) {$h$};

\end{tikzpicture}
\end{center}
Now the vertex sum from \eqref{eq:q-trivalent} is
\[
 q_\Gamma(u)=\omega(x,u)+\omega(gx,u)
        =\omega((g+I)Bu,u).
\]
Writing \(A=(g+I)B\), since $q_\Gamma(u)=\omega(Au,u)=u^tA^tJ_0u$, the symmetric matrix is
\[Q_\Gamma=\Sym(A^tJ_0)
=-J_0\left(A-\frac{\tr A}{2}I\right).
\]
\begin{proposition}\label{prop:torus-det}
For a Fuchsian once-holed torus, including the cuspidal case,
the form $Q_\Gamma$ satisfies
\begin{equation}\label{eq:torus-det}
 \det Q_\Gamma
 =\frac{2-\tr(ghg^{-1}h^{-1})}{(2-\tr(gh^{-1}))^2}>0.
\end{equation}
\end{proposition}
\begin{proof}
For a \(2\times2\) matrix,
\[
 \det\left(A-\frac{\tr A}{2}I\right)
 =\det A-\frac{(\tr A)^2}{4}.
\]
Using Cayley--Hamilton for \(g,h\) and the notation above gives
\[
 \det A=\frac{(X+2)(2-Y)}{\Delta},\qquad
 \tr A=-2\left(1+\frac{X-Y}{\Delta}\right).
\]
Consequently,
\begin{align*}
 \det Q_\Gamma
 &=\frac{(X+2)(2-Y)\Delta-(\Delta+X-Y)^2}{\Delta^2}\\
 &=\frac{4-X^2-Y^2-Z^2+XYZ}{\Delta^2}.
\end{align*}
The same Cayley--Hamilton trace identity gives
\[
 \tr(ghg^{-1}h^{-1})=X^2+Y^2+Z^2-XYZ-2,
\]
which proves~\eqref{eq:torus-det}. A spin surface with a single boundary has Neveu--Schwarz boundary (since the total number of Ramond boundaries is even). Thus the peripheral commutator of a Fuchsian one-holed torus has trace \(-2\cosh(L/2)\le-2\).  Changing the lifts of \(g,h\) does not change their commutator. Thus the numerator is positive.
\end{proof}
To prove that $Q_\Gamma$ is positive definite, again it is enough to calculate at one point in each spin component then use nondegeneracy and connectedness of Teichm\"uller space with variable boundary lengths.  Take
\[
g=\epsilon\begin{pmatrix}2&1\\1&1\end{pmatrix},
\qquad
h=\delta\begin{pmatrix}1&1\\1&2\end{pmatrix}.
\]
then 
\[
Q_\Gamma=
\begin{cases}
2I,&\epsilon=\delta,\\
\frac25I,&\epsilon=-\delta.
\end{cases}
\]
is positive definite.

\subsection{The planar theta to dumbbell transition}  \label{thedum}

We verify the isometry of Theorem~\ref{thm:flip} explicitly for
the Whitehead move that replaces the middle edge of the planar
theta graph by the bridge of the dumbbell. Assume the cuffs are
acyclic and retain $T$ from~\eqref{eq:planar-T}, so that the theta
matrix is $Q_\theta=-J_0T^{-1}$.

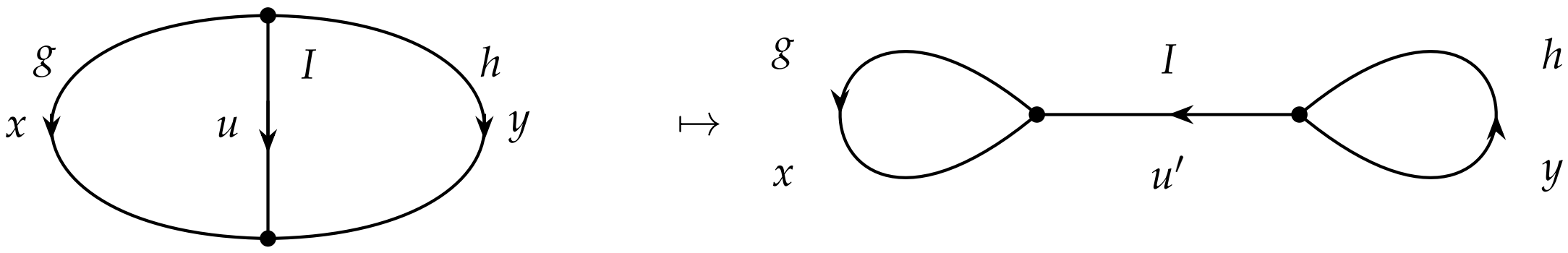
\begin{center}
\begin{tikzpicture}[scale=1.2,
  edge/.style={line width=.8pt},
  vertex/.style={circle,fill=black,inner sep=1.5pt},
  arr/.style={-{Stealth[length=2.2mm]},line width=.8pt}
]

\coordinate (top) at (0,.85);
\coordinate (bot) at (0,-.85);

\draw[edge] (top)
  .. controls (-2.2,.82) and (-2.2,-.82) .. (bot);
\draw[edge] (top) -- (bot);
\draw[edge] (top)
  .. controls (2.2,.82) and (2.2,-.82) .. (bot);

\draw[arr] (-1.65,.10) -- (-1.65,-.10);
\draw[arr] (0,.20) -- (0,-.20);
\draw[arr] (1.65,.10) -- (1.65,-.10);

\node[vertex] at (top) {};
\node[vertex] at (bot) {};

\node[left]  at (-1.72,0) {$x$};
\node[left]  at (-.10,0) {$u$};
\node[right] at (1.72,0) {$y$};
\node[right] at (3,0) {$\mapsto$};
\node[left]  at (-1.5,.5) {$g$};
\node[right] at (.12,.48) {$I$};
\node[right] at (1.5,.5) {$h$};

\end{tikzpicture}
\raisebox{-0.2\height}{
\begin{tikzpicture}[scale=1.6,
  edge/.style={line width=.8pt},
  vertex/.style={circle,fill=black,inner sep=1.5pt},
  directed/.style={
    line width=.8pt,
    postaction={decorate},
    decoration={
      markings,
      mark=at position .50 with {\arrow{Stealth}}
    }
  }
]

\coordinate (vL) at (-0.75,0);
\coordinate (vR) at ( 0.75,0);

\draw[directed]
  (vL)
  .. controls (-2.25,1.25) and (-2.25,-1.25) .. (vL);

\draw[directed]
  (vR)
  .. controls (2.25,-1.25) and (2.25,1.25) .. (vR);

\draw[directed]
  (vR) -- (vL);

\node[vertex] at (vL) {};
\node[vertex] at (vR) {};

\node[left] at (-2.05,.35) {$g$};
\node[left] at (-2.05,-.35) {$x$};

\node[right] at (2.05,.35) {$h$};
\node[right] at (2.05,-.35) {$y$};

\node[above] at (0,.15) {$I$};
\node[below] at (0,-.15) {$u'$};

\end{tikzpicture}}

\end{center}

The move retains the coefficients $x,y$ on the two unflipped edges.
With the bridge oriented as shown, the dumbbell cycle equations are
\[
 (g-I)x=-u',\qquad (h-I)y=u'.
\]
Thus the theta coordinate is $u=-x-y=Tu'$, and the transition
from theta to dumbbell coordinates is $u'=T^{-1}u$.

The dumbbell vertex sum is
\[
 \omega(-x,gx)+\omega(hy,-y)
 =\omega(x+y,u')
 =\omega(u',Tu').
\]
Hence $Q_{\mathrm{db}}=J_0T$. Since $\tr T=0$, Lemma~\ref{lem:tracezero}
gives
\[
 T^tQ_\theta T=-T^tJ_0=J_0T=Q_{\mathrm{db}},
\]
which is~\eqref{eq:flip-isometry} in these coordinates.

\end{document}